\let\ORIlabel\label
\let\ORIrefstepcounter\refstepcounter
\AddToHook{package/hyperref/before}{
    \let\label\ORIlabel
    \let\refstepcounter\ORIrefstepcounter
}
\documentclass[final,onefignum,onetabnum]{siamart220329}
\usepackage{amsfonts,amsmath,mathrsfs,bm,mathtools}
\usepackage{amssymb}
\usepackage[notref,notcite]{showkeys}
\usepackage{graphicx}
\usepackage{wrapfig}
\usepackage{subfig}
\usepackage{float}
\usepackage{bbm}
\usepackage{algorithmic}
\usepackage{color,soul}
\usepackage{tikz}
\usepackage{tikz-3dplot}
\usepackage{booktabs}

\newtheorem{remark}[theorem]{Remark}

\newcommand{\vertiii}[1]{{\left\vert\kern-0.25ex\left\vert\kern-0.25ex\left\vert #1 
\right\vert\kern-0.25ex\right\vert\kern-0.25ex\right\vert}}

\usepackage{array} 

\mathtoolsset{showonlyrefs=true}

\makeatletter
\newcommand*\bigcdot{\mathpalette\bigcdot@{.5}}
\newcommand*\bigcdot@[2]{\mathbin{\vcenter{\hbox{\scalebox{#2}{$\m@th#1\bullet$}}}}}
\makeatother

\title{Prior-Informed Tensor-Free Proximal Methods for Bilinear Inverse Problems
with Application to Diffuse Optical Tomography}

\author{
J.~Pardo~Herencia\footnotemark[1] \footnotemark[2]\hspace{1mm}, L. Schätzle\footnotemark[1]
}

\begin{document}
\maketitle

\renewcommand{\thefootnote}{\fnsymbol{footnote}}
\footnotetext[1]{Aalto University, Department of Mathematics and Systems Analysis, P.O.~Box 11100, FI-00076 Aalto, Finland ({\tt jaime.pardo@aalto.fi}, {\tt lisa.schatzle@aalto.fi}).}
\footnotetext[2]{Corresponding author.}

\begin{abstract} 
  Bilinear inverse problems are encountered in many applications where both the quantity of interest and parameters describing the forward model are unknown. Tensorial lifting provides a convenient framework for reformulating such problems as a linear inverse problem in a higher-dimensional matrix variable. However, the resulting increase in dimension may lead to significant computational and memory requirements. In this work, we consider tensor-free proximal methods in which the lifted iterates are represented through low-rank singular value decompositions and computed using randomized partial singular value decompositions. Particular attention is given to incorporating prior information on the unknowns through the Hilbert-space matrices defining the weighted projective norm, rather than through separate penalty terms. For Gaussian priors, we exploit dominant prior directions to obtain a reduced representation that preserves the relevant prior information while decreasing the computational cost. We also introduce an edge-promoting and sparsity approach based on a lagged-diffusivity motivated strategy, where the Hilbert-space matrices are updated iteratively to encode total-variation-type and $\ell_1$-type information into the weighted projective norm. The proposed methods are evaluated numerically on a two-dimensional blind deconvolution problem and applied to diffuse optical tomography with uncertainty in the forward operator. The numerical results demonstrate that prior information can be incorporated effectively through the geometry of the lifted problem.
\end{abstract}

\renewcommand{\thefootnote}{\arabic{footnote}}

\begin{keywords}
bilinear inverse problem, tensor-free methods, tensorial lifting, Gaussian priors, total variation regularization, randomized singular value decomposition, diffuse optical tomography
\end{keywords}

\begin{AMS}
    65J22, 65J20, 65K10, 65C20
\end{AMS}

\pagestyle{myheadings}
\thispagestyle{plain}
\markboth{J.~PARDO~HERENCIA, L. SCHÄTZLE}{PRIOR-INFORMED TENSOR-FREE METHODS FOR BILINEAR INVERSE PROBLEMS}

\section{Introduction}

Bilinear inverse problems constitute an important class of inverse problems \cite{Engl_Hanke-Bourgeois_Neubauer_2000, Kaipio_Somersalo_2005} that arise in numerous real-world applications, such as blind deconvolution \cite{Ahmed_Recht_Romberg_2014, Michailovich_Tannenbaum_2007} or computed tomography \cite{Baguer_Leuschner_Schmidt_2020, gilton_model_2021, Tassiopoulou_Koukiou_Anastassopoulos_2024}, amongst others. Typically, the unknowns in this kind of problems are the signal to be recovered and the underlying parameters of the forward model. A common approach to tackle them is to reformulate them as linear problems using tensorial lifting, where the two variables are combined into a single variable living in a higher-dimensional space~\cite{beinert_non-convex_2018}.


The main computational drawback of tensorial lifting arises due to the increase in dimensionality of the problem, which now becomes the product of the dimensions of the two original variables. Consequently, solving the problem requires a considerably higher computational effort. A potential strategy to circumvent this issue is to use tensor-free proximal methods \cite{beinert_tensor-free_2021}. These methods exploit the singular value decomposition (SVD) of the iterates in such a way that the iterates of the lifted variable are never computed explicitly throughout the minimisation process, but they are approximated by their low-rank truncated SVDs, motivated by the rank-one constraint arising from the tensorial lifting formulation.

Building upon this, the central research objective in this work is to investigate the incorporation of prior information about the variables into this class of algorithms. We show that this can be done by appropriately modifying the topologies of the Hilbert spaces where the original variables live, and more specifically, the symmetric positive definite matrices $H_1$ and $H_2$, which play an essential role in the computation of the partial SVDs of the iterates. In particular, we discuss in detail how to construct these matrices so that they capture information about Gaussian priors, edge-promoting priors and sparsity priors. The prior-based construction of the matrices $H_1$ and $H_2$ opposes to the consideration of additional regularisation terms in the objective function acting on the individual variables, which, under the tensorial lifting formulation, may either be impossible to handle in a tensor-free manner or even result in a non-convex objective function.

\subsection{Outline} The remainder of the article is organised as follows. A tensor-free approach to solve bilinear inverse problems is described in Section \ref{sec:tensorfree_formulation}. Next, Section \ref{sec:hilbert_geometry} presents how the topology of the spaces we are working in can be chosen accordingly to account for prior information on the unknowns, and how this can be incorporated into the tensor-free algorithm. We consider three different types of prior assumptions: (i) Gaussian priors, (ii) edge-preserving priors and (iii) sparsity priors, all of which are described in Section \ref{sec:priors}. Section \ref{sec:numerical_experiments} presents two real-world applications where this kind of prior-informed algorithms can be employed, and specifically focuses on a large-scale problem appearing in diffuse optical tomography (DOT). For this application, the development of a tensor-free algorithm is described in detail and the numerical experiments confirm the validity of these methods. Finally, the conclusions and further discussions are included in Section \ref{sec:conclusion}.

\section{Tensor-Free Formulation of Bilinear Inverse Problems} \label{sec:tensorfree_formulation}

This section presents a tensor-free approach to solve bilinear inverse problems under a tensorial lifting formulation. The basic approach was originally presented in \cite{beinert_tensor-free_2021}, which we complete with further modifications to accelerate computations.

\subsection{Tensorial Lifting of Bilinear Inverse Problems}

Consider a finite-dimensional bilinear inverse problem
\begin{equation} \label{eq:bilinear_inverse_problem}
    \mathcal{B}(x,y) = b \:,
\end{equation}
where $x\in\mathbb{R}^{N_1}$ and $y\in\mathbb{R}^{N_2}$ are the unknowns, $\mathcal{B}:\mathbb{R}^{N_1}\times\mathbb{R}^{N_2}\to\mathbb{R}^M$ is a bilinear operator and $b\in\mathbb{R}^M$ is the exact data without noise \cite{li_unified_2015}. We assume that the vector spaces $\mathbb{R}^{N_1}$, $\mathbb{R}^{N_2}$ and $\mathbb{R}^M$ are equipped with their own inner products, induced by symmetric positive definite matrices $H_1$, $H_2$ and~$K$, respectively, which we define as
\begin{subequations}
\begin{gather}
    \langle x,y \rangle_{H_1} = x^TH_1y \:, \quad\text{for all } x,y\in\mathbb{R}^{N_1} \:, \\
    \langle x,y \rangle_{H_2} = x^TH_2y \:, \quad\text{for all } x,y\in\mathbb{R}^{N_2} \:, \\
    \langle x,y \rangle_{K} = x^TKy \:, \quad\text{for all } x,y\in\mathbb{R}^{M} \:.
\end{gather}
\end{subequations}
Tensorial lifting is based on the following universal property of bilinear operators \cite{ryan_tensor_2002}.

\begin{proposition} \label{prop:univprop}
    For every bilinear mapping $\mathcal{B}:\mathbb{R}^{N_1}\times\mathbb{R}^{N_2}\to\mathbb{R}^M$, there exists a unique linear mapping $\Tilde{\mathcal{B}}:\mathbb{R}^{N_1}\otimes\mathbb{R}^{N_2}\to\mathbb{R}^M$ such that $\mathcal{B}(x,y) = \Tilde{\mathcal{B}}(w)$, where $w := x\otimes y$. In our finite-dimensional setting, we identify $\mathbb{R}^{N_1}\otimes\mathbb{R}^{N_2}\cong\mathbb{R}^{N_1\times N_2}$, where $x\otimes y$ corresponds to $xy^T$.
\end{proposition}

\begin{proof}
    The existence and uniqueness of $\tilde{\mathcal{B}}$ follow directly from the universal property of the tensor product. For further discussion, see Section $1.2$ in \cite{ryan_tensor_2002}. 
\end{proof}

Naturally, the space $\mathbb{R}^{N_1\times N_2}$ can be equipped with an inner product defined as
\begin{equation}
    \langle x_1y_1^T, x_2y_2^T \rangle_{H_1\otimes H_2} \coloneqq \langle x_1,x_2 \rangle_{H_1} \langle y_1,y_2 \rangle_{H_2} \:,
\end{equation}
for all $x_1,x_2\in\mathbb{R}^{N_1}$ and $y_1,y_2\in\mathbb{R}^{N_2}$. Denoting by $\Tilde{\mathcal{B}}:\mathbb{R}^{N_1\times N_2}\to\mathbb{R}^M$ the unique linear mapping associated to the bilinear mapping $\mathcal{B}$, the bilinear inverse problem~\eqref{eq:bilinear_inverse_problem} can be reformulated as a linear inverse problem of the form
\begin{equation} \label{eq:linear_inverse_problem}
    \Tilde{\mathcal{B}}(w) = b \:,
\end{equation}
where $w\in\mathbb{R}^{N_1\times N_2}$ is the unknown and must satisfy $\text{rank}(w) = 1$. The solutions $x^*$ and $y^*$ to \eqref{eq:bilinear_inverse_problem} can be identified, up to a multiplicative constant, as the only left and right singular vectors of the rank-one solution $w^*$ to \eqref{eq:linear_inverse_problem}, respectively.

Since a rank-one solution exists by construction, the linear inverse problem \eqref{eq:linear_inverse_problem} can be equivalently reformulated as a rank-minimisation problem of the form
\begin{equation} \label{eq:minrank}
\begin{split}
    \min \quad & \text{rank}(w) \\
    \text{subject to} \quad & \Tilde{\mathcal{B}}(w) = b \:.
\end{split}
\end{equation}
Recall that the rank functional, corresponding to the number of non-zero singular values of the argument, is non-convex. Instead, we consider a relaxed version of problem $\eqref{eq:minrank}$, where the rank functional is replaced by its convex envelope over the unit ball of matrices induced by the operator norm, that is, the set of matrices whose largest singular value does not exceed one \cite{fazel_matrix_2002}. Such a convex surrogate is the nuclear norm, defined as the sum of singular values of the argument. Nevertheless, since the variables of \eqref{eq:bilinear_inverse_problem} are assumed to live in non-arbitrary Hilbert spaces whose inner products are induced by $H_1$ and $H_2$, it is natural to work with the associated weighted SVD and the corresponding projective norm \cite{beinert_tensor-free_2021}.

\begin{definition} \label{def:svd}
    Let $w$ be a rank-$R$ matrix in $\mathbb{R}^{N_1\times N_2}$. The weighted singular value decomposition of $w$ with respect to $\langle\,\cdot\,,\,\cdot\,\rangle_{H_1}$ and $\langle\,\cdot\,,\,\cdot\,\rangle_{H_2}$ is given by
    \begin{equation*}
        w = \sum_{k=1}^R \sigma_k \, \Tilde{u}_k\Tilde{v}_k^T \:,
    \end{equation*}
    with $\Tilde{u}_k := H_1^{-1/2} u_k$ and $\Tilde{v}_k := H_2^{-1/2} v_k$, where
    \begin{equation*}
        \sum_{k=1}^R \sigma_k \, u_kv_k^T
    \end{equation*}
    is the standard SVD of $H_1^{1/2}w(H_2^{1/2})^T$ with respect to the Euclidean inner products. The matrices $H_1^{-1/2}$ and $H_2^{-1/2}$ here denote the Cholesky factors of $H_1$ and $H_2$, respectively.
\end{definition}

\begin{definition} \label{def:projective_norm}
    For matrices $U\in\mathbb R^{N_1\times R}$ and $V\in\mathbb R^{N_2\times R}$, let $u_i$ and $v_i$ denote their respective $i^\text{th}$ columns. The projective norm of a rank-$R$ matrix $w$ is defined as
    \begin{equation*}
        \lVert w \rVert_{\pi(H_1,H_2)} := \inf_{U,V} \left\{ \sum_{i=1}^R \lVert u_i \rVert_{H_1} \lVert v_i \rVert_{H_2} \::\: w = \sum_{i=1}^R u_iv_i^T \right\} = \sum_{k=1}^R \sigma_k \:,
    \end{equation*}
    where $\sigma_k$ denote the singular values of $w$ from Definition \ref{def:svd}.
\end{definition}

Using the projective norm from Definition \ref{def:projective_norm} as the convex envelope of the rank functional over the the unit ball of matrices induced by the corresponding operator norm, the convex relaxation of problem \eqref{eq:minrank} is given by
\begin{equation} \label{eq:minprojnorm}
\begin{split}
    \min \quad & \lVert w \rVert_{\pi(H_1,H_2)} \\
    \text{subject to} \quad & \Tilde{\mathcal{B}}(w) = b \:.
\end{split}
\end{equation}
Under certain isometry properties of the bilinear operator, the solution to \eqref{eq:minprojnorm} is guaranteed to be a good approximation of the true rank-one solution to the associated rank-minimisation problem. Although the uniqueness guarantees of the convex relaxation remain out of the scope of this paper, further details can be found in \cite{recht_guaranteed_2010}.

In real-world applications, the exact data is typically unknown, and approximate noisy data $b^\delta$ satisfying $\lVert \mathcal{B}(x,y) - b^\delta \rVert_K \leq \delta$ is provided instead. Using the Lagrange duality of the corresponding constrained projective norm minimisation problem, the problem to be solved becomes
\begin{equation} \label{eq:noisyproblem}
    \min\quad \frac{1}{2} \lVert \Tilde{\mathcal{B}}(w) - b^\delta \rVert_K^2 + \alpha \lVert w \rVert_{\pi(H_1,H_2)} \:,
\end{equation}
where $\alpha>0$ can be chosen in accordance to the noise level $\delta$.

\subsection{Tensor-Free Proximal Methods for Lifted Bilinear Problems} \label{sec:tensorfree_algorithm}

Note that the objective function in \eqref{eq:noisyproblem} is convex, since it is the sum of two convex terms, namely, the data fidelity term $F\big(\Tilde{\mathcal{B}}(w)\big)$ and regularisation term $G(w)$, respectively. Moreover, the data fidelity term is differentiable, but the regularisation term is not. For this reason, we employ the \textit{Fast Iterative Shrinkage Thresholding Algorithm} (FISTA) \cite{beck_fast_2009, nesterov_method_1983} to solve the problem, a first-order proximal method in which a momentum-based update of the iterates promotes faster convergence \cite{jin_proximal_2025,parikh_proximal_2014}. Briefly speaking, in each iteration of the algorithm, we first minimise the data fidelity term by applying a gradient-descent step, and subsequently minimise the regularisation term by applying its proximal operator. In particular, starting from an initial guess $w^{(0)} = w^{(-1)}$ and $t_0 = 0$, we iterate for $n\geq0$ according to
\begin{subequations}
\begin{gather}
    t_{n+1} = \frac{1 + \sqrt{1 + 4t_n^2}}{2} \:, \label{eq:momentum_parameter_FISTA} \\[1mm]
    \hat{w}^{(n)} = w^{(n)} + \frac{t_n-1}{t_{n+1}}\left( w^{(n)} - w^{(n-1)} \right) \:, \label{eq:momentum_variable_FISTA} \\[1mm]
    w^{(n+1)} = \text{prox}_{\alpha\tau\lVert\,\cdot\,\rVert_{\pi(H_1,H_2)}} \left( \hat{w}^{(n)} - \tau \nabla\left( F\circ\Tilde{\mathcal{B}}\right)\left(\hat{w}^{(n)}\right)\right) \:, \label{eq:prox_grad_FISTA}
\end{gather}
\end{subequations}
where $\tau>0$. To ensure the convergence of the method to the global minimiser, the step size $\tau$ is chosen such that $0\leq\tau\leq1/L$, where $L$ is the Lipschitz constant of the gradient of the data fidelity function \cite{jin_proximal_2025}.

In order to develop the proposed proximal algorithm to solve \eqref{eq:noisyproblem}, we require formulas for the gradient of the data fidelity term and the proximal operator of the regularisation term. The gradient of the data fidelity term can be computed as
\begin{equation}
    \nabla \left(F\circ\Tilde{\mathcal{B}}\right) (w) = \tilde{\mathcal{B}}^*_{H_1\otimes H_2,\,K}\left( \Tilde{\mathcal{B}}(w) - b^\delta \right) = H_1^{-1} \tilde{\mathcal{B}}^*\left( K(\Tilde{\mathcal{B}}(w) - b^\delta) \right) H_2^{-1} \:,
\end{equation}
where $\tilde{\mathcal{B}}^*_{H_1\otimes H_2,\,K}$ and $\tilde{\mathcal{B}}^*$ denote the adjoint of the linear operator $\tilde{\mathcal{B}}$ when computed with respect to $\langle\,\cdot\,,\,\cdot\,\rangle_{H_1\otimes H_2}$ and $\langle\,\cdot\,,\,\cdot\,\rangle_K$, and the Frobenius and Euclidean inner products, respectively. The proximal operator of the regularisation term corresponds to a soft singular value thresholding computed with respect to $\langle\,\cdot\,,\,\cdot\,\rangle_{H_1}$ and $\langle\,\cdot\,,\,\cdot\,\rangle_{H_2}$. In particular, given the weighted SVD
\begin{equation} \label{eq:svd}
    w = \sum_{k=1}^R \sigma_k \, \Tilde{u}_k\Tilde{v}_k^T
\end{equation}
with respect to $\langle\,\cdot\,,\,\cdot\,\rangle_{H_1}$ and $\langle\,\cdot\,,\,\cdot\,\rangle_{H_2}$ of a rank-$R$ matrix $w$, the proximal operator of the regularisation term corresponds to \cite{beinert_tensor-free_2021}
\begin{equation}
    \textup{prox}_{\alpha\tau \lVert\,\cdot\,\rVert_{\pi(H_1,H_2)}}(w) = \sum_{k=1}^R S_{\alpha\tau}(\sigma_k) \, \Tilde{u}_k\Tilde{v}_k^T \:,
\end{equation}
where the operator $S_\tau(t)$ is defined as
\begin{equation}
    S_\tau(t) := \begin{cases}
        \: t - \tau \:, & t>\tau \:, \\
        \: t + \tau \:, & t<-\tau \:, \\
        \: 0 \:, & \text{otherwise.}
    \end{cases}
\end{equation}

Recall, however, that the main computational drawback of tensorial lifting is the increase in dimensionality of the problem. Hence, instead of computing the iterates explicitly in each iteration, we work with their low-rank partial SVDs, motivated by the application of singular value thresholding in every iteration and the underlying rank-one constraint. Instead of using deterministic methods to compute SVDs~\cite{beinert_tensor-free_2021}, we instead propose a modification of the probabilistic method described in \cite{halko_finding_2011}, which we present in further detail in Appendix \ref{app:rsvd}.

This approach efficiently computes accurate partial weighted SVDs of low-rank matrices and matrices with rapidly decaying singular values. Briefly speaking, it constructs a small random matrix whose column and row range span approximates that of the original matrix, and then computes its weighted SVD using standard deterministic algorithms. Besides reducing computational cost for large dense matrices, this approach does not require explicit access to the matrix, but only the ability to evaluate its left and right action on vectors, making it particularly suitable for tensor-free computations. Moreover, the expected approximation error can be bounded in terms of the first neglected singular value, yielding accurate decompositions when a sufficient number of singular values is retained.

For our purpose, given the weighted SVD \eqref{eq:svd} of the current iterate $w^{(n)}$, of rank~$R$, the application of the linear operator $\tilde{\mathcal{B}}$ can be expressed in terms of the original bilinear operator $\mathcal{B}$ via
\begin{equation}
    \Tilde{\mathcal{B}} \left(w^{(n)}\right) = \sum_{k=1}^{R} \sigma_k \, \Tilde{\mathcal{B}}\left( u_k v_k^T \right) = \sum_{k=1}^{R} \sigma_k \, \mathcal{B}\left( u_k, v_k \right) \:.
\end{equation}
Moreover, the left- and right-hand actions of the adjoint operator $\tilde{\mathcal{B}}^*$ are given by
\begin{subequations}
\begin{gather}
    \Tilde{\mathcal{B}}^*(z) \, y = \big[\mathcal{B}(\,\cdot\,,y)\big]^*(z) \:, \quad\text{for all } y\in\mathbb{R}^{N_2} \text{ and } z\in\mathbb{R}^M \:, \\[1.5mm]
    \big[\Tilde{\mathcal{B}}^*(z)\big]^* \, x = \big[\mathcal{B}(x,\,\cdot\,)\big]^*(z) \:, \quad\text{for all } x\in\mathbb{R}^{N_1} \text{ and } z\in\mathbb{R}^M \:.
\end{gather}
\end{subequations}
These expressions provide the necessary left- and right-hand actions of the argument in~\eqref{eq:prox_grad_FISTA} in a tensor-free manner, allowing its SVD to be computed using the probabilistic method described in Appendix \ref{app:rsvd}, followed by singular value thresholding.

\section{Prior Information Through Hilbert-Space Geometry} \label{sec:hilbert_geometry}

As an immediate consequence of Definitions \ref{def:svd} and \ref{def:projective_norm}, the value of the regularisation term in~\eqref{eq:noisyproblem} strongly depends on the matrices $H_1$ and $H_2$. These matrices not only define a metric on the vector spaces of the original variables, but also provide the directions which are more likely to occur in the solution. When considering SVDs with respect to the inner products induced by these matrices, the left and right singular vectors corresponding to large singular values are more likely to contribute to the solutions~$x^*$ and~$y^*$, respectively, than those corresponding to small ones. In this way, incorporating all prior information about the original variables $x$ and $y$ into the matrices~$H_1$ and~$H_2$, respectively, may favour the desired solution. This is motivated by the following characterisation of the projective norm \cite{haeffele_structured_2020}.

\begin{proposition} \label{prop:projnorm}
    For matrices $U\in\mathbb R^{N_1\times R}$ and $V\in\mathbb R^{N_2\times R}$, let $u_i$ and $v_i$ denote their respective $i^\text{th}$ columns. The projective norm $\lVert\,\cdot\,\rVert_{\pi(H_1,H_2)}$ (see Definition \ref{def:projective_norm}) can also be characterised as
    \begin{equation*}
        \lVert w \rVert_{\pi(H_1,H_2)} = \inf_{U,V} \left\{ \frac{1}{2} \sum_{i=1}^R \Big( \lVert u_i \rVert_{H_1}^2 + \lVert v_i \rVert_{H_2}^2 \Big) \::\: w = \sum_{i=1}^R u_iv_i^T \right\} \:.
    \end{equation*}
\end{proposition}

\begin{proof}
    See Appendix \ref{app:projnorm} for a detailed proof.
\end{proof}

As a consequence of Proposition \ref{prop:projnorm}, any additional quadratic regularisation terms involving the original variables can be incorporated into the projective norm regularisation term in \eqref{eq:noisyproblem} by appropriately choosing $H_1$ and $H_2$. In this way, the objective function of \eqref{eq:noisyproblem} is simplified, thereby reducing the overall computational cost of the algorithm, while also allowing for the incorporation of additional regularisation terms that would otherwise be impossible to handle in a tensor-free manner.

In order to solve \eqref{eq:noisyproblem}, we propose an algorithm that dynamically updates the auxiliary matrices $H_1$ and $H_2$ during the iterations in FISTA. Specifically, these matrices are redefined every fixed number of iterations, potentially based on the current estimate of the solution, after which FISTA is restarted. This creates an outer loop comprising a sequence of optimisation processes, each of which with a fixed Hilbert-space geometry, which is updated between successive processes until convergence. Algorithm~\ref{alg:tensorfree} provides a schematic outline of the proposed iteratively reweighted tensor-free FISTA to solve lifted bilinear problems.

\begin{algorithm}
\caption{Iteratively reweighted tensor-free FISTA for a lifted bilinear problem}
\label{alg:tensorfree}
\begin{algorithmic}
\vspace{1mm}
\STATE \textbf{Input:} SVD of initial guess, regularisation parameter $\alpha$ and the number of iterations $n_\text{rew}$ between topology updates. \vspace{1mm}
\STATE Determine initial matrices $H_1$ and $H_2$.
\WHILE{stopping criterion is not satisfied}
    \FOR{$j = 1,2,\ldots,n_\text{rew}$}
        \STATE Update momentum parameter in FISTA as in \eqref{eq:momentum_parameter_FISTA}.
        \STATE Update current iterate using previous momentum as in \eqref{eq:momentum_variable_FISTA}.
        \STATE Apply gradient-descent step and singular value thresholding as in \eqref{eq:prox_grad_FISTA}.
    \ENDFOR
    \STATE Update matrices $H_1$ and $H_2$.
    \STATE Recompute step size $\tau$.
    \STATE Reset momentum parameter in FISTA.
\ENDWHILE
\STATE $x\gets\text{First left singular vector of the current iterate}$
\STATE $y\gets\text{First right singular vector of the current iterate}$ \vspace{1mm}
\RETURN Estimates $x$ and $y$
\vspace{1mm}
\end{algorithmic}
\end{algorithm}

At the time being, no convergence guarantees are available for Algorithm~\ref{alg:tensorfree}, since the update strategy for $H_1$ and $H_2$ does not ensure that such matrices eventually stabilise, potentially leading to oscillations. Moreover, although FISTA is guaranteed to converge for each inner subproblem, terminating the inner iterations after a fixed number $n_\text{rew}$ does not ensure its global minimum has already been found. Hence, Algorithm~\ref{alg:tensorfree} is not guaranteed to find the global minimiser of \eqref{eq:noisyproblem}, but it employs all available prior information to find a faithful estimate of the solution to~\eqref{eq:bilinear_inverse_problem}.

As an example, a simple update to the Hilbert-space geometries may consist in promoting directions corresponding to dominant singular values of the current estimate, referred to as Hilbert space reweighting in \cite{beinert_tensor-free_2021}. This is achieved by reducing the weights associated to non-dominant singular directions proportionally to their singular values, thereby promoting rank-one solutions. For example, given the current iterate of rank $R$ with singular values~$\sigma_k$ and left singular vectors $\Tilde{u}_k$, $k = 1,\dots,R$, the updated Hilbert-space geometry is described by
\begin{equation}
    H_1^\text{new} := H_1^{(0)} -\sum_{k=1}^R \lambda \, \frac{\sigma_k}{\sigma_1} \left(H_1^{(0)} \Tilde{u}_k\right) \left(H_1^{(0)} \Tilde{u}_k\right)^T \:,
\end{equation}
where $0\leq\lambda<1$ and $H_1^{(0)}$ is the original symmetric positive definite matrix defining the inner product space of the first variable. The update for $H_2$ is defined analogously using the right singular vectors.

\begin{remark}
    Updating the Hilbert-space geometries of the problem changes the metric in the Hilbert space where the lifted variable lives. For this reason, the Lipschitz constant of the gradient of the data fidelity term will be different, which has a direct impact on the step size $\tau$ that can be used in FISTA. In order to ensure the convergence of the inner loops, the Lipschitz constant of the gradient of the data fidelity term needs to be recomputed after every update of $H_1$ and $H_2$, and the step size $\tau$ needs to be chosen again to ensure that $0\leq\tau\leq1/L$ at all times.
\end{remark}

\section{Incorporation of Prior Information into the Projective Norm} \label{sec:priors} This section discusses how to incorporate the prior information about the variables in the original bilinear inverse problem into the weight matrices $H_1$ and $H_2$ defining the projective norm. In particular, we focus in three different types of priors: (i) Gaussian priors, (ii) edge-promoting priors and (iii) sparsity priors.

\subsection{Gaussian Priors and Dominant Prior Subspaces} \label{sec:gaussian_priors}

Consider the bilinear inverse problem $\mathcal{B}(x,y) = b^\delta$, where $b^\delta$ is corrupted by noise approximately following a normal distribution $\mathcal{N}(0,\Gamma)$. Moreover, assume $x\sim\mathcal{N}(0,\Gamma_x)$ and $y\sim\mathcal{N}(0,\Gamma_y)$. In this setting, the prior distributions of the variables $x$ and $y$ are
\begin{equation}
    \pi(x) \propto \exp\left(-\frac{1}{2}\lVert x \rVert_{\Gamma_x^{-1}}^2 \right) \quad\text{and}\quad \pi(y) \propto \exp\left(-\frac{1}{2}\lVert y \rVert_{\Gamma_y^{-1}}^2 \right) \:,
\end{equation}
and the likelihood distribution is
\begin{equation}
    \pi(b^\delta\mid x,y) \propto \exp\left(-\frac{1}{2}\lVert \mathcal{B}(x,y) - b^\delta \rVert_{\Gamma^{-1}}^2 \right) \:.
\end{equation}
In the Bayesian framework, the joint posterior distribution is given by
\begin{equation} \label{eq:posterior}
\begin{split}
    \pi(x,y\mid b^\delta) & \propto \pi(b^\delta \mid x,y)\,\pi(x)\,\pi(y) \\[1mm]
    & = \exp\left(-\frac{1}{2}\left(\lVert \mathcal{B}(x,y) - b^\delta \rVert_{\Gamma^{-1}}^2 + \lVert x \rVert_{\Gamma_x^{-1}}^2 + \lVert y \rVert_{\Gamma_y^{-1}}^2 \right)\right) \:.
\end{split}
\end{equation}

The maximum a posteriori (MAP) estimate is obtained by maximising the joint posterior distribution \eqref{eq:posterior}, which is equivalent to solving
\begin{equation} \label{eq:mingaussian}
    \min\quad \lVert \mathcal{B}(x,y) - b^\delta \rVert_{\Gamma^{-1}}^2 + \lVert x \rVert_{\Gamma_x^{-1}}^2 + \lVert y \rVert_{\Gamma_y^{-1}}^2 \:.
\end{equation}
Following the tensorial lifting formulation in Section \ref{sec:tensorfree_formulation}, and denoting the lifted variable as $w = xy^T$, problem \eqref{eq:mingaussian} can be address by considering instead the lifted problem
\begin{equation}
    \min\quad \lVert \tilde{\mathcal{B}}(w) - b^\delta \rVert_{\Gamma^{-1}}^2 + \lVert x \rVert_{\Gamma_x^{-1}}^2 + \lVert y \rVert_{\Gamma_y^{-1}}^2 + \alpha \lVert w \rVert_{\pi(\Gamma_x^{-1},\Gamma_y^{-1})} \:,
\end{equation}
where $\tilde{\mathcal{B}}$ is the linear operator associated to the bilinear operator~$\mathcal{B}$ described in Proposition \ref{prop:univprop}, and $\alpha>0$ is the regularisation parameter. The choice $H_1 = \Gamma_x^{-1}$ and~$H_2 = \Gamma_y^{-1}$ in the projective norm arises naturally from the geometry that has been assumed for the Hilbert spaces where the variables $x$ and $y$ live. By Proposition~\ref{prop:projnorm}, the behaviour of the two squared-norm penalty terms is approximately captured by the projective norm term. Hence, by appropriately choosing a new regularisation parameter $\tilde{\alpha}>0$, the minimisation problem~\eqref{eq:mingaussian} can be approximated by
\begin{equation} \label{eq:mingaussian2}
    \min\quad \lVert \tilde{\mathcal{B}}(w) - b \rVert_{\Gamma^{-1}}^2 + \tilde{\alpha} \lVert w \rVert_{\pi(\Gamma_x^{-1},\,\Gamma_y^{-1})} \:,
\end{equation}
which can now be solved using the tensor-free algorithm described in Section \ref{sec:tensorfree_algorithm}.

\subsubsection{Spectral Decompositions of the Prior Covariance Matrices} \label{sec:gaussian_priors_dominant}

To simplify computations involving the covariance matrices, we work with their spectral decompositions. We illustrate this procedure for the covariance matrix $\Gamma_x$ associated with $x$, but the same approach applies to $\Gamma_y$. Let the spectral decomposition of $\Gamma_x$ be $\Gamma_x = U_x\Lambda_xU_x^T$, where $U_x$ is an orthogonal matrix, and define $\tilde{x} := U_x^Tx$, which represents the original variable $x$ in the eigenbasis of $\Gamma_x$. Observe that
\begin{equation}
    \lVert \tilde{x} \rVert^2_{\Lambda_x^{-1}} = \tilde{x}^T \Lambda_x^{-1} \tilde{x} = x^T U_x \Lambda_x^{-1} U_x^T x = x^T \Gamma_x^{-1} x = \lVert x \rVert^2_{\Gamma_x^{-1}} \:.
\end{equation}
Denoting the corresponding lifted variable as $\tilde{w} = \tilde{x}y^T$, Proposition \ref{prop:projnorm} implies that
\begin{equation}
    \lVert w \rVert_{\pi(\Gamma_x^{-1},\,\Gamma_y^{-1})} = \lVert \tilde{w} \rVert_{\pi(\Lambda_x^{-1},\,\Gamma_y^{-1})} \:.
\end{equation}
This change of basis is reflected in the lifted variable as
\begin{equation}
    w = xy^T = U_x U_x^T xy^T = U_x \tilde{x}y^T = U_x \tilde{w} \:.
\end{equation}
Consequently, the new forward operator and its adjoint are now given by
\begin{equation}
    \tilde{\mathcal{B}}_{\Gamma_x^{-1}}(\,\cdot\,) := \tilde{\mathcal{B}}(U_x\,\cdot\,) \quad\text{and}\quad \tilde{\mathcal{B}}^*_{\Gamma_x^{-1}}(\,\cdot\,) := U_x^T \tilde{\mathcal{B}}^*(\,\cdot\,) \:,
\end{equation}
since $\tilde{\mathcal{B}}_{\Gamma_x^{-1}}(\tilde{w}) = \tilde{\mathcal{B}}(U_x\tilde{w}) = \tilde{\mathcal{B}}(w)$ and
\begin{equation}
\begin{split}
    \langle \tilde{\mathcal{B}}_{\Gamma_x^{-1}} (\tilde{w}), z \rangle_{\Gamma^{-1}} & 
    = \langle \tilde{\mathcal{B}}(w), z \rangle_{\Gamma^{-1}} = \langle w, \tilde{\mathcal{B}}^*(z) \rangle_{\Gamma^{-1}} \\[1.5mm]
    & = \langle U_x\tilde{w}, \tilde{\mathcal{B}}^*(z) \rangle_{\Gamma^{-1}} = \langle \tilde{w}, U_x^T \tilde{\mathcal{B}}^*(z) \rangle_{\Gamma^{-1}} \:.
\end{split}
\end{equation}
In other words, in this new basis, problem \eqref{eq:mingaussian2} is equivalent to
\begin{equation} \label{eq:mingaussian3}
    \min\quad \lVert \tilde{\mathcal{B}}_{\Gamma_x^{-1}}(\tilde{w}) - b \rVert_{\Gamma^{-1}}^2 + \alpha \lVert \tilde{w} \rVert_{\pi(\Lambda^{-1},\,\Gamma_y^{-1})} \:,
\end{equation}
Once an optimal solution to \eqref{eq:mingaussian3} has been found, the solution $\tilde{x}^*$, expressed in the eigenbasis of the covariance matrix $\Gamma_x$, is, up to a multiplicative constant, given by the left singular value associated to the dominant singular value. The solution $x^*$ can later be obtained as $x^* = U_x \tilde{x}^*$.

When the eigenvalues of the covariance matrix $\Gamma_x$ decay exponentially fast, the solution $x^*$ is mostly described by the eigenvectors associated with its dominant eigenvalues. In other words, the components of $\tilde{x}^*$ corresponding to small eigenvalues are approximately zero. Hence, retaining only the eigenvectors associated to the $k\ll N_1$ largest eigenvalues provides a good approximation of the solution to \eqref{eq:mingaussian2}, while simplifying significantly the computational cost of the algorithm. For this purpose, we instead consider a truncated spectral decomposition
\begin{equation}
    \Gamma_x \approx \Gamma_x^{(k)} := U_x^{(k)}\Lambda_x^{(k)}(U_x^{(k)})^T 
\end{equation}
of the covariance matrix $\Gamma_x$ and proceed as described above. Note that the operator norm of the difference between $\Gamma_x$ and its truncated approximation is controlled by the largest neglected eigenvalue. Thus, retaining a sufficient number of eigenvalues ensures an accurate approximation.

\subsection{Edge-Promoting Priors via Lagged Diffusivity} \label{sec:edge_promoting_priors}

In certain applications, the solution to \eqref{eq:bilinear_inverse_problem} is known to be approximately piecewise constant. In these situations, incorporating edge-promoting priors \cite{pan_regularization_2019, rudin_nonlinear_1992} into the auxiliary matrices~$H_1$ and $H_2$ in the tensor-free algorithm could yield more faithful and less noisy reconstructions. In the following sections, we focus on two different types of edge-promoting priors: (a) total variation prior and (b) Perona-Malik prior.

\subsubsection{Total Variation Prior} \label{sec:tv} Consider a smoothened total variation functional~\cite{hannukainen_total_2026, helin_edge-promoting_2022} which penalises variations in the gradient of the signal and therefore promotes piecewise constant solutions while preserving sharp transitions. This smoothened total variation functional is given by
\begin{equation}
    \text{TV}_T(x) = \int_{\Omega} r\left(|\nabla x|\right) \, \mathrm{d}s \quad\text{with } r(t) = \sqrt{t^2+T^2}  \approx |t| \:,
\end{equation}
where the parameter $0<T\ll1$ ensures differentiability and $\Omega$ is the domain of interest.  In the discrete setting, where $x\in\mathbb{R}^{N_1}$ corresponds to the discretised signal, the smoothened total variation functional is given by
\begin{equation} \label{eq:discrete_TV}
    \text{TV}_T(x) \approx \sum_{j=1}^{N_1} \sqrt{\left|(Dx)_j\right|^2 + T^2} \:,
\end{equation}
where $D$ is a finite difference matrix corresponding to the gradient operator. Differentiating \eqref{eq:discrete_TV} by each of the components of $x$ gives
\begin{equation}
    \frac{\partial}{\partial x_i} \, \text{TV}_T(x) = \sum_{j=1}^{N_1} D_{ji} \, \frac{(Dx)_j}{\sqrt{\left|(Dx)_j\right|^2 + T^2}} \:,
\end{equation}
and therefore,
\begin{equation} \label{eq:TV_gradient}
    \nabla \text{TV}_T(x) = H(x) x \quad \text{with } H(x) = D^T W(x) D \:,
\end{equation}
where
\begin{equation}\label{eq:TV_matrix}
    W(x) = \text{diag}\left( \frac{1}{\sqrt{\left|(Dx)_1\right|^2 + T^2}} ,\: \dots ,\: \frac{1}{\sqrt{\left|(Dx)_{N_1}\right|^2 + T^2}} \right) \:.
\end{equation}
In this way, the gradient of the smoothened total variation can be expressed as a matrix-vector multiplication involving the signal itself. This implies that the regularisation term approximately behaves as a squared norm with an $x$-dependent weight matrix, which can thus be used as the weight matrix in the projective norm. This further implies that no additional total variation regularisation terms in the objective function are required.

Note, however, that the matrix $H(x)$ is not constant, but depends on the signal~$x$. For this reason, we take a similar approach to that in the lagged diffusivity method \cite{hannukainen_total_2026} and update the weight matrices in the outer loop using the solution to the previous subprocess. Specifically, the left singular vector associated with the dominant singular value of the previous iterate is used to update the weight matrix as in \eqref{eq:TV_gradient}.

\subsubsection{Perona-Malik prior} Consider a Perona-Malik functional~\cite{harhanen_edge-enhancing_2015, Perona_Malik_1990} which smooths out small fluctuations in the signal to reduce noise while leaving steep gradients unaltered. The functional corresponding to the Perona-Malik prior is given by
\begin{equation}
    \text{PM}_T(x) = \int_{\Omega} r\left(|\nabla x|\right) \, \mathrm{d}s \quad\text{with } r(t) = \frac{T^2}{2} \log\left(1+\frac{t^2}{T^2}\right) \:,
\end{equation}
where the parameter $T>0$ determines a smoothening threshold and $\Omega$ is the domain of interest. Similar to the total variation, in the discrete setting, where $x\in\mathbb{R}^{N_1}$ corresponds to the discretised signal, the Perona-Malik functional is given by
\begin{equation} \label{eq:discrete_PM}
    \text{PM}_T(x) \approx \frac{T^2}{2} \sum_{j=1}^{N_1} \log\left( 1 + \frac{\left|(Dx)_j\right|^2}{T^2} \right) \:,
\end{equation}
where $D$ is a finite difference matrix corresponding to the gradient operator. Differentiating \eqref{eq:discrete_PM} by each of the components of $x$ gives
\begin{equation}
    \frac{\partial}{\partial x_i} \, \text{PM}_T(x) = \sum_{j=1}^{N_1} D_{ji} \, \frac{(Dx)_j}{1 + \frac{\left|(Dx)_j\right|^2}{T^2}} \:,
\end{equation}
and consequently,
\begin{equation} \label{eq:PM_gradient}
    \nabla \text{PM}_T(x) = H(x) x \:, \quad\text{with } H(x) = D^T W(x) D \:,
\end{equation}
where
\begin{equation}
    W(x) = \text{diag}\left( \left(1 + \frac{\left|(Dx)_1\right|^2}{T^2}\right)^{-1} ,\: \dots ,\: \left(1 + \frac{\left|(Dx)_{N_1}\right|^2}{T^2}\right)^{-1} \right) \:.
\end{equation}
Once again, as for the total variation, since the gradient of the Perona-Malik functional can be expressed as a matrix-vector multiplication, the functional itself approximately behaves as a squared norm of the signal $x$ to be reconstructed. For this reason, the Perona-Malik functional can be incorporated into the regularisation term by constructing the weight matrix as in \eqref{eq:PM_gradient}, similar to the total variation term. Nevertheless, the non-convexity and the stronger influence of the Perona-Malik functional might introduce significant instabilities in the algorithm.

\subsection{Sparsity-Promoting Prior} \label{sec:sparsity_priors}

A commonly-used regularisation technique in inverse problem is the sparsity-promoting $\ell_1$ penalty
\begin{equation}
    \lVert x \rVert_1 := \int_\Omega |x| \, \mathrm{d}s \:,
\end{equation}
which penalises large values of the signal within the domain $\Omega$. In the discrete setting, where $x\in\mathbb{R}^{N_1}$ corresponds to the discretised signal, and using the approximation of the absolute value presented in Section \ref{sec:tv}, the functional can be approximated as
\begin{equation}
    \lVert x \rVert_1 \approx \sum_{j=1}^{N_1} |x_j| \approx \sum_{j=1}^{N_1} \sqrt{x_j^2 + T^2} \:,
\end{equation}
where the parameter $0<T\ll1$ ensures differentiability. Since
\begin{equation}
    \frac{\partial}{\partial x_i} \lVert x \rVert_1 \approx \frac{x_i}{\sqrt{x_i^2 + T^2}} \:,
\end{equation}
the gradient can be approximated as
\begin{equation} \label{eq:sparsity_gradient}
    \nabla \lVert x \rVert_1 \approx H(x) x \quad\text{with } H(x) = \text{diag}\left( \frac{1}{\sqrt{x_1^2 + T^2}} ,\: \dots ,\: \frac{1}{\sqrt{x_{N_1}^2 + T^2}} \right) \:.
\end{equation}
In this way, by constructing the weight matrix $H_1$ as in \eqref{eq:sparsity_gradient}, $\ell_1$ regularisation can be incorporated into the projective norm term of \eqref{eq:noisyproblem} without the need of considering additional terms in the objective function or considering its proximal operator. Despite the simplicity of this approximation, the numerical experiments in Section \ref{sec:numerical_experiments} support the incorporation of the prior information into the projective norm regularisation and the practical efficacy of this regularisation technique.

\section{Applications and Numerical Experiments} \label{sec:numerical_experiments}

This section discusses two different applications and describes the numerical experiments performed to illustrate the validity of prior-informed tensor-free algorithms to solve bilinear inverse problems. In particular, a tensor-free FISTA is first developed to solve a small test bilinear problem in blind deconvolution. Next, after a detailed discussion, a similar algorithm is employed to solve a large-scale problem in DOT, and its performance is characterised when assuming different types of prior knowledge on the unknowns.

\subsection{Blind Deconvolution} Consider a two-dimensional blind deconvolution problem, where we aim to recover an image $X\in\mathbb{R}^{N\times N}$ from the measurement data stored in $B\in\mathbb{R}^{N\times N}$. These measurements are obtained by applying filter kernels from the collection $\{K_i\}_{i\,=1}^{m}\subset\mathbb{R}^{M\times M}$. Mathematically, the problem can be formulated as
\begin{equation} \label{eq:deconvolution}
    \sum_{i=1}^{8} y_i K_i \ast X = B \:,
\end{equation}
where $X\in\mathbb{R}^{N\times N}$ represents the unknown image and $y\in\mathbb{R}^{m}$ encodes the unknown contribution of each kernel to the measurements. After vectorisation of \eqref{eq:deconvolution}, the blind deconvolution problem becomes a bilinear inverse problem of the form
\begin{equation}
    \sum_{i=1}^{m} y_i A_i x = b_i \:,
\end{equation}
where $x = \text{vec}(X)\in\mathbb{R}^{N^2}$ and $b = \text{vec}(B) \in\mathbb{R}^{N^2}$ represent the vectorised image and measurement data, respectively. The matrices $A_i\in\mathbb{R}^{\smash{N^2\times N^2}}$, where $i=1,\dots,M$, represent the linear convolution operators associated to the kernels $K_i$, mapping the vectorised image $x$ to the vectorised convolution $\text{vec}(K_i\ast X)$.

\begin{figure}
    \centering
    \hfill
    \subfloat[Randomly generated filters \label{fig:random_kernels}]{
        \includegraphics[height=0.3\textwidth]{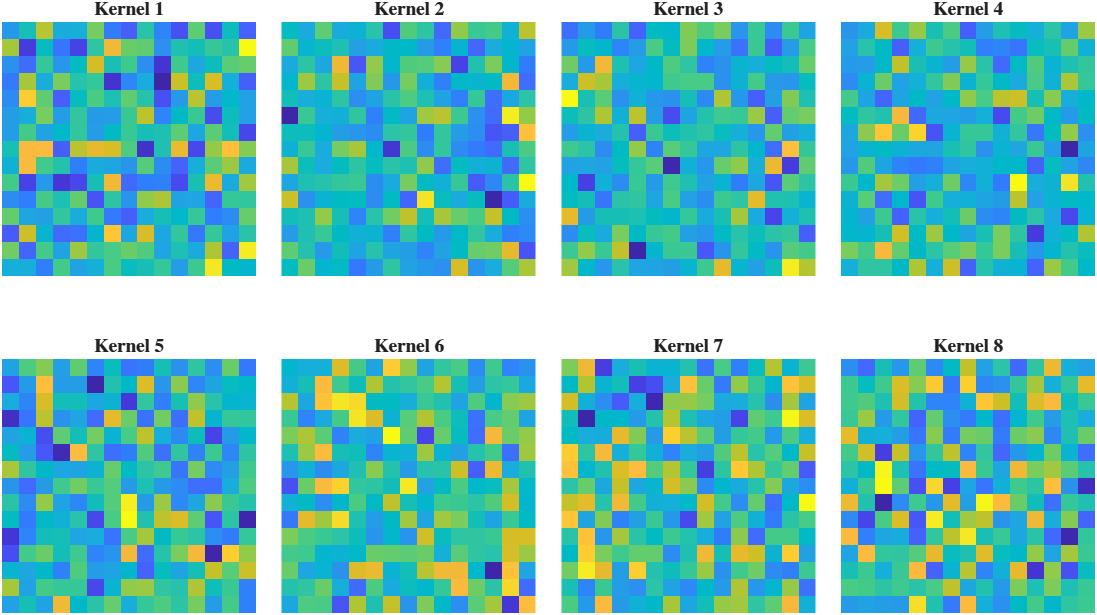}
    }
    \hfill
    \subfloat[Noisy filtered image \label{fig:random_blurred}]{
        \includegraphics[height=0.29\textwidth]{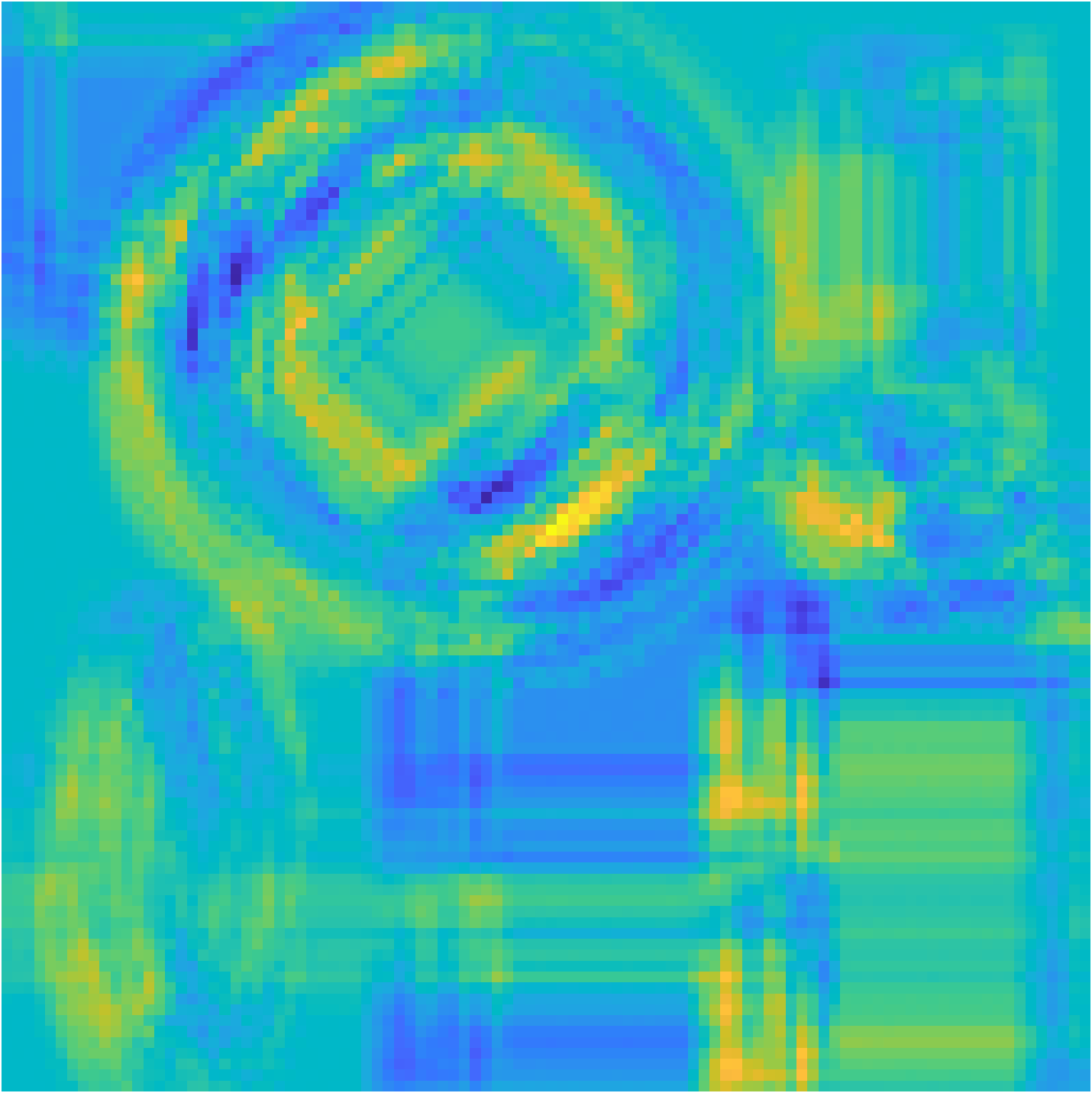}
    } 
    \hfill \null \vspace{1mm}
    \caption{Collection of randomly generated filter kernels used to transform the image.}
    \label{fig:random_data}
\end{figure}

\begin{figure}
    \centering
    \subfloat[Original image and contribution vector \label{fig:original_deconvolution}]{
        \includegraphics[width=0.47\textwidth]{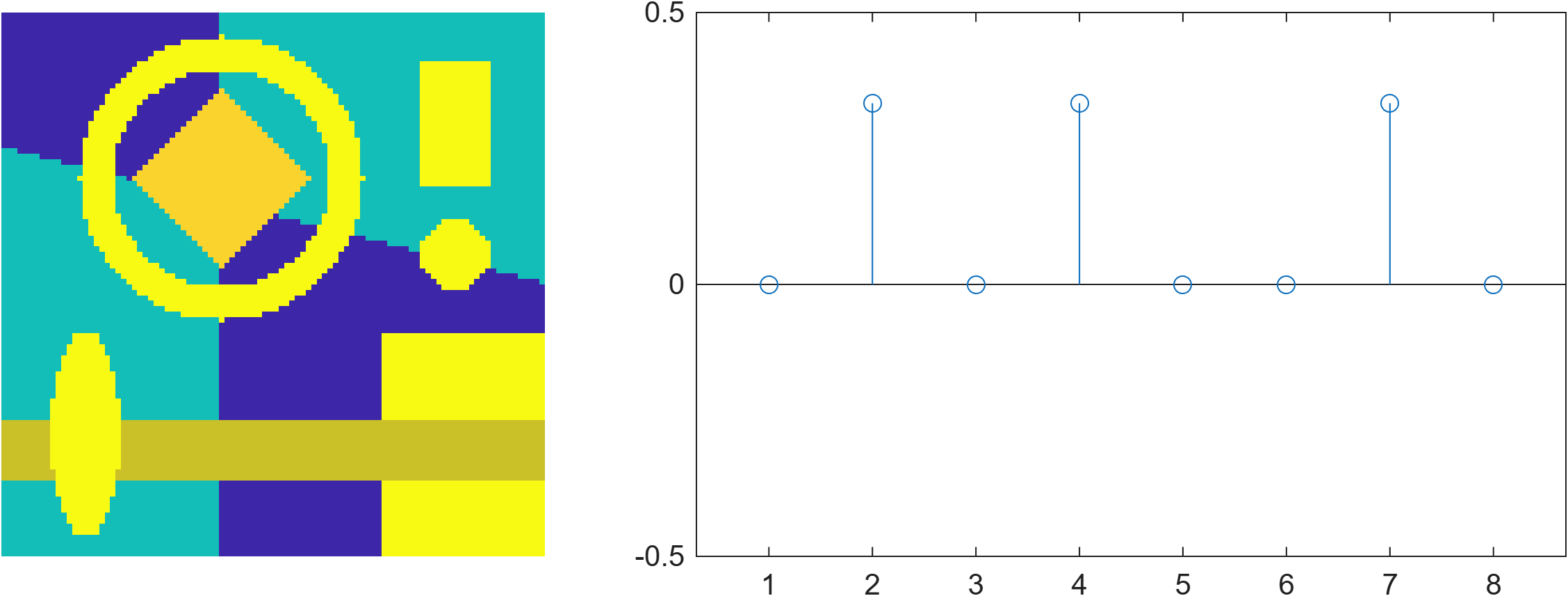}
    }
    \hfill
    \subfloat[No regularisation \label{fig:random_case1}]{
        \includegraphics[width=0.47\textwidth]{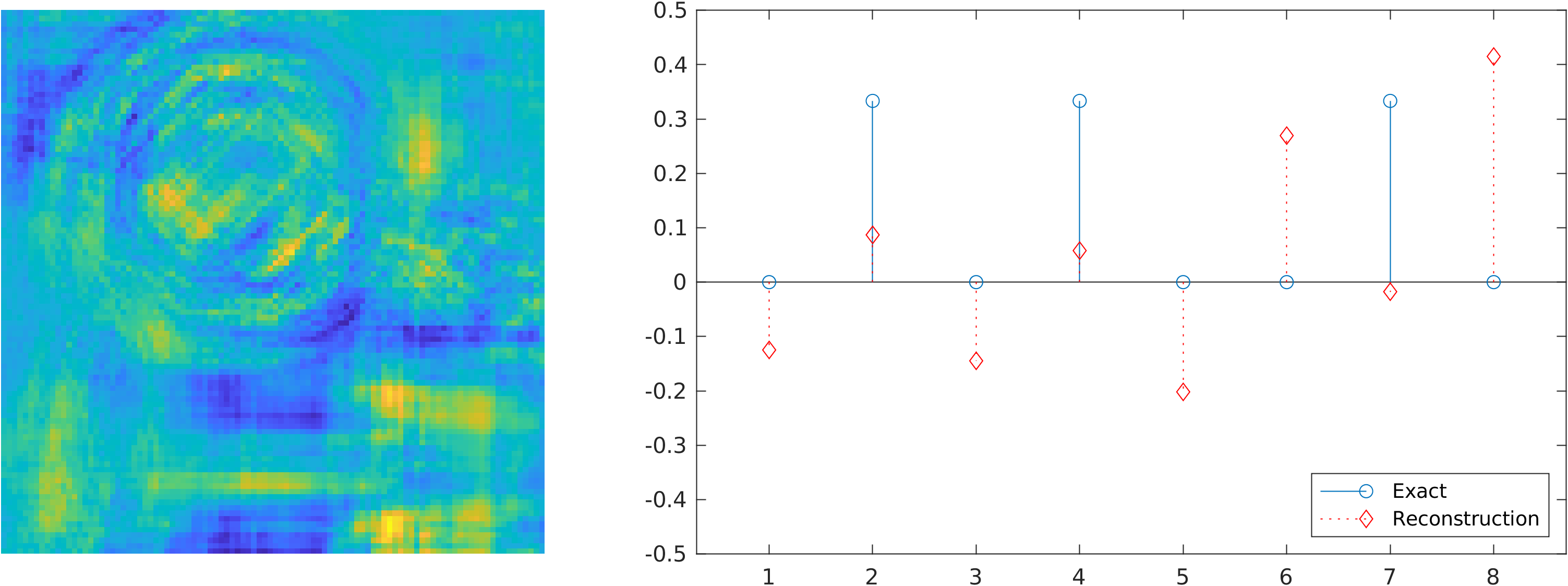}
    }
    \hfill
    \subfloat[TV regularisation on $x$ \label{fig:random_case2}]{
        \includegraphics[width=0.47\textwidth]{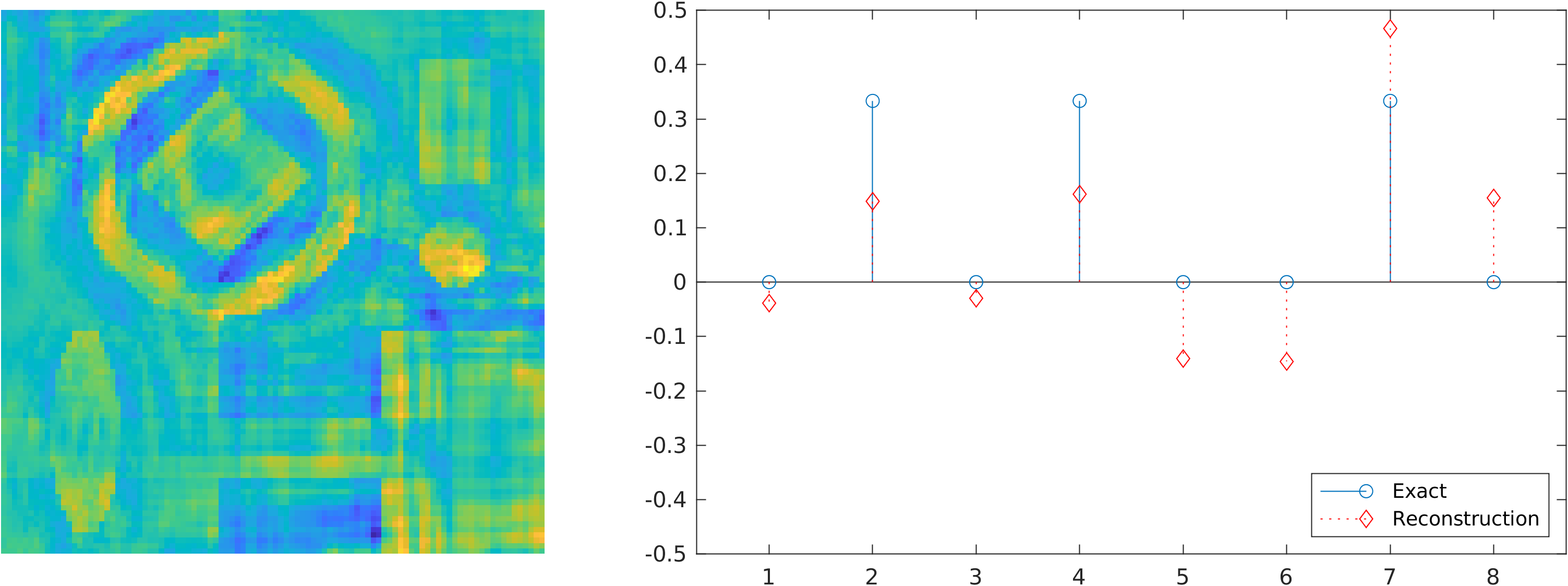}
    }
    \hfill
    \subfloat[TV regularisation and $\ell_1$ regularisation \label{fig:random_case3}]{
        \includegraphics[width=0.47\textwidth]{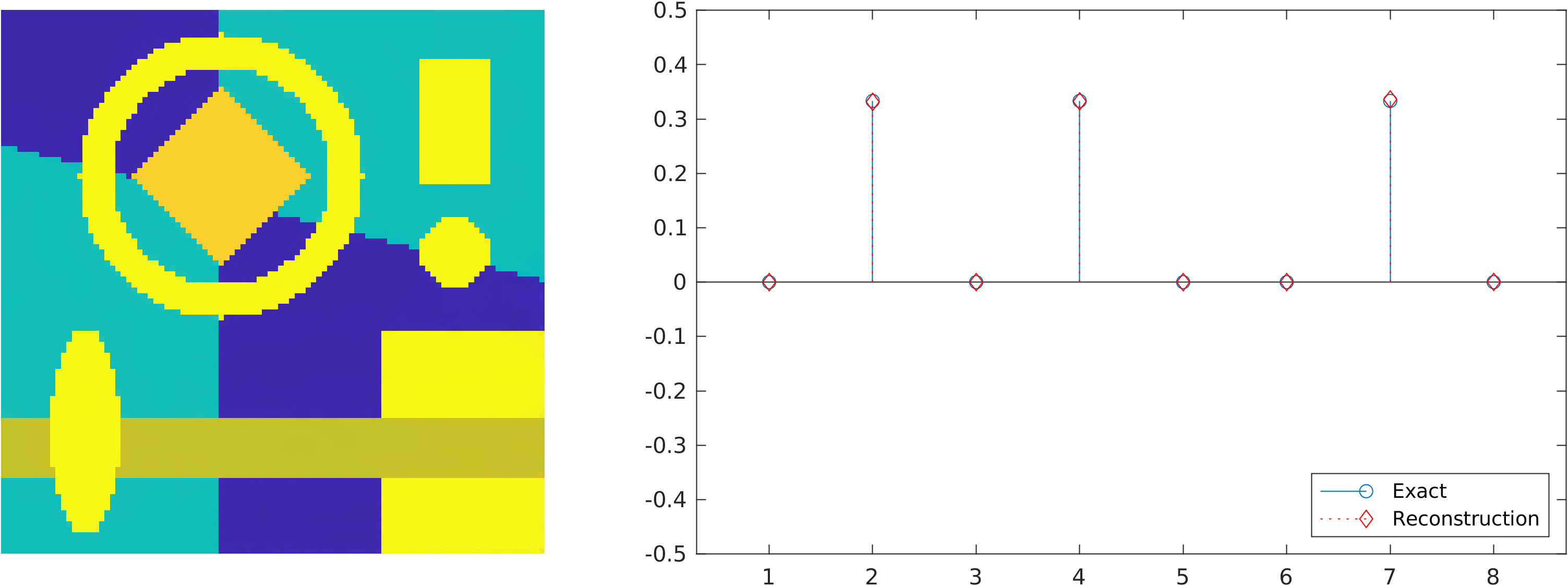}
    }
    \hfill
    \subfloat[PM regularisation on $x$ \label{fig:random_case4}]{
        \includegraphics[width=0.47\textwidth]{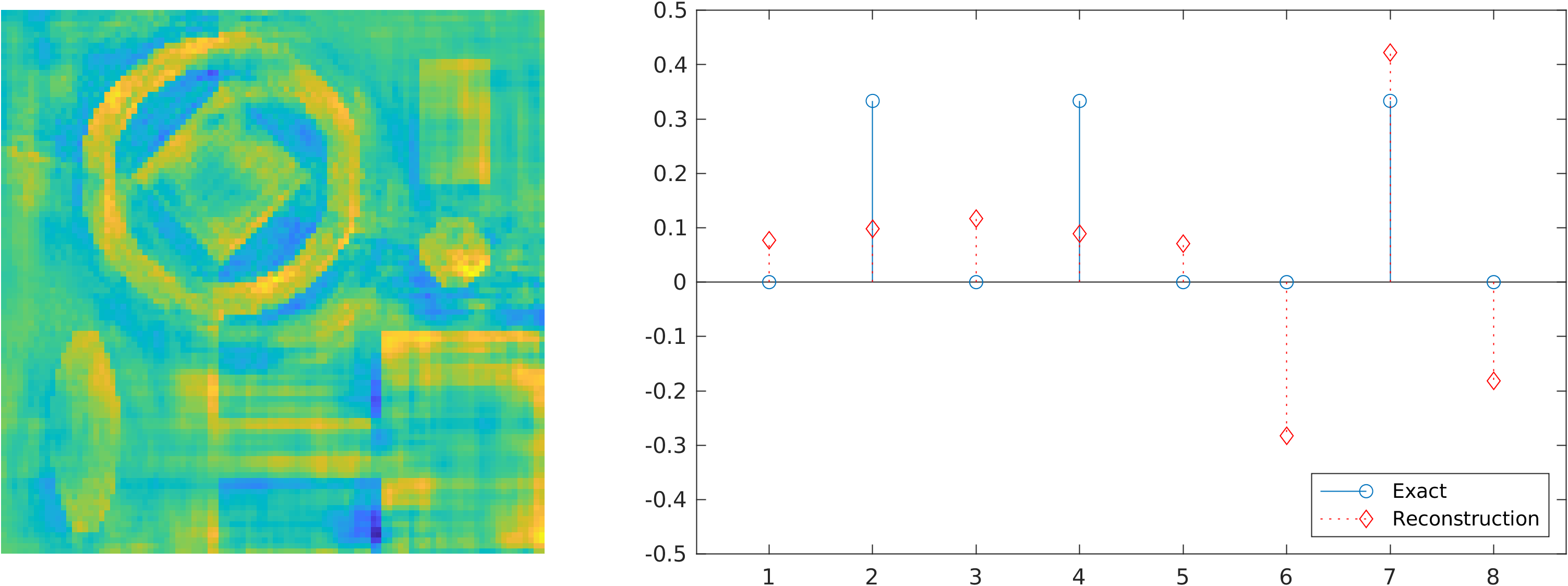}
    }
    \hfill
    \subfloat[PM regularisation and $\ell_1$ regularisation ($y$) \label{fig:random_case5}]{
        \includegraphics[width=0.47\textwidth]{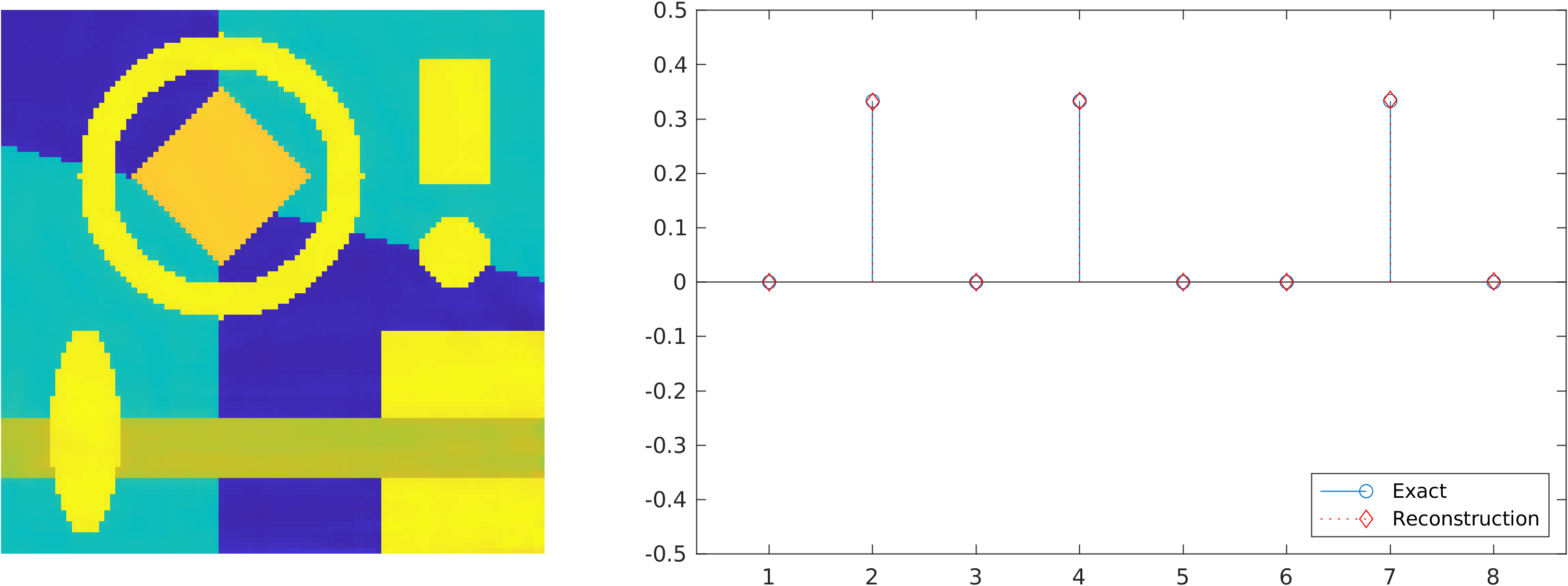}
    } \vspace{1mm}
    \caption{Original and reconstructed variables obtained using different prior-informed tensor-free algorithms to solve a two-dimensional blind deconvolution problem.}
    \label{fig:random}
\end{figure}

\begin{figure}
    \centering
    \hfill
    \subfloat[Mexican hat kernels with varying variance \label{fig:mexican_kernels}]{
        \includegraphics[height=0.3\textwidth]{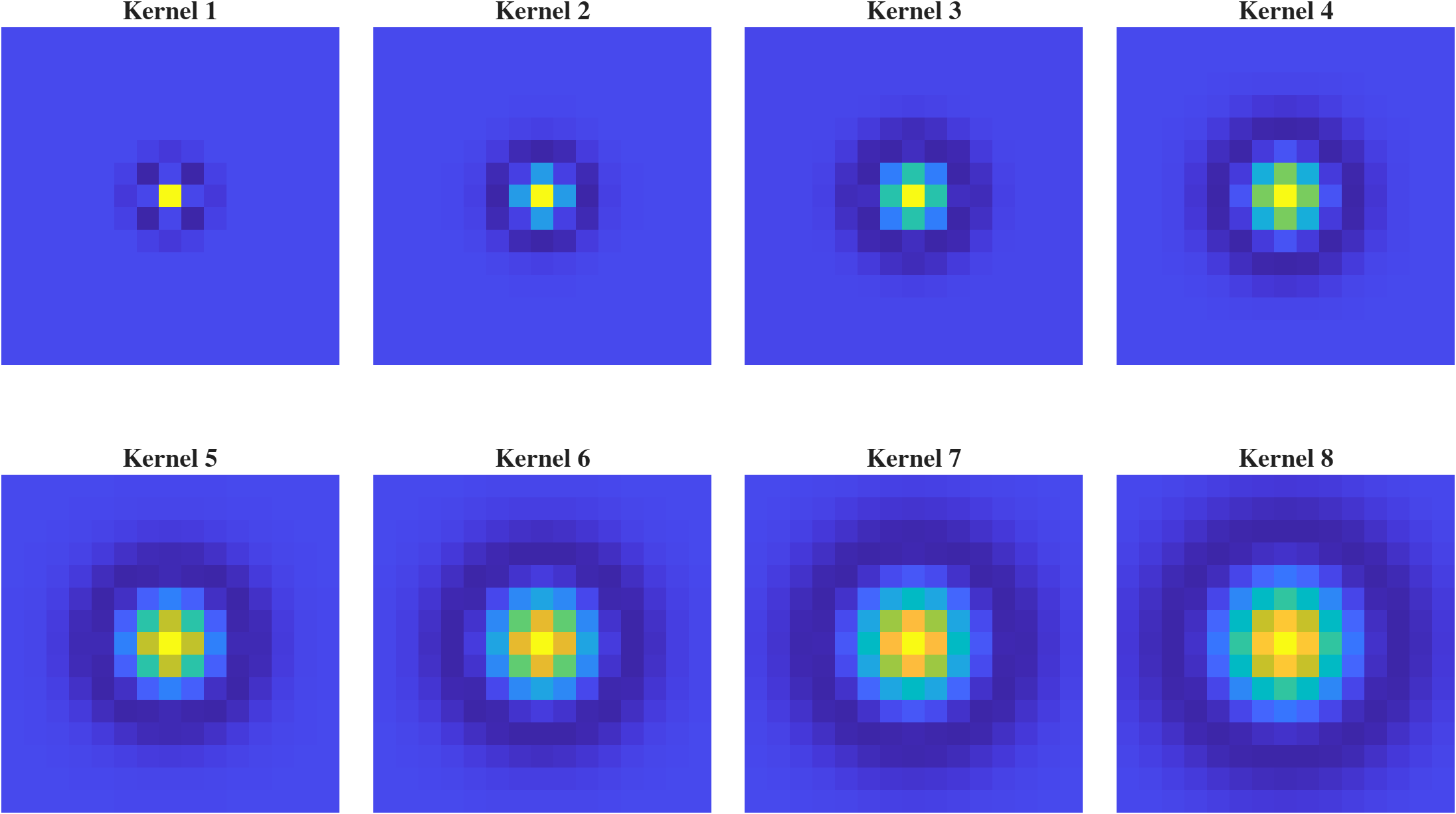}
    }
    \hfill
    \subfloat[Noisy filtered image \label{fig:mexican_blurred}]{
        \includegraphics[height=0.29\textwidth]{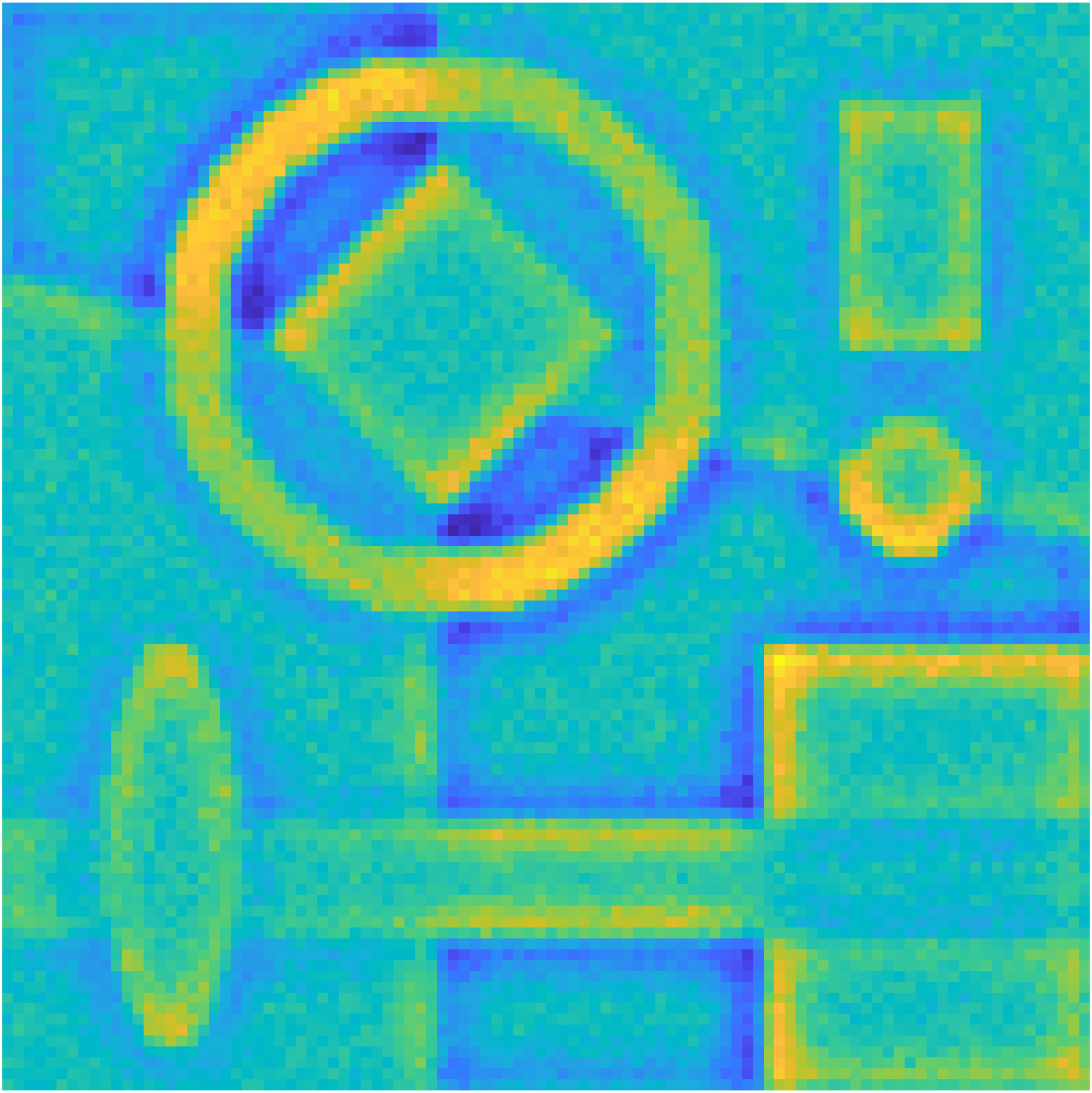}
    } 
    \hfill \null \vspace{1mm}
    \caption{Collection of filter kernels used to transform the image.}
    \label{fig:mexican_data}
\end{figure}

In order to assess the performance of the prior-informed algorithms, we assume that the following variables are known: Let $X\in\mathbb{R}^{100\times100}$ be the matrix corresponding to the image in Figure \ref{fig:original_deconvolution}, which we transform using a collection $\{K_i\}_{i\,=1}^{8}\subset\mathbb{R}^{15\times 15}$ of different random kernels, whose entries have been independently sampled from a standard normal distribution, and which are depicted in Figure~\ref{fig:random_kernels}. Moreover, let the vector $y$ be such that its only non-zero entries are~$y_2=y_4=y_7=\frac{1}{3}$. The filtered image, which is contaminated with $20\,\%$ white noise to simulate a more realistic scenario, is shown in Figure \ref{fig:mexican_blurred}.

We compare the reconstructions obtained using different prior-informed algorithms, combining an edge-preserving prior on the image $X$ and a sparsity prior on the contribution vector $y$. When using total variation and sparsity regularisation, the smoothening parameter is set to $T = 10^{-6}$, whereas the smoothening threshold parameter in the Perona-Malik regularisation is set to $T = 10^{-1}$. In all experiments, we fix the initial step size $\tau_0 = 0.95 / L \approx 2.24\times10^{-4}$, where $L$ is the Lipschitz constant of the gradient of the data fidelity function, estimated numerically in our code, and the regularisation parameter, which is set to either~$\alpha = 10$ and $\alpha = 5000$ depending on whether total variation or Perona-Malik regularisation is employed. The update of the matrices~$H_1$ and $H_2$ takes place every $50$ iterations. Moreover, the oversampling parameter involved in the computation of randomised SVDs is set to $p=5$ (see Appendix \ref{app:projnorm}), and common random numbers are used in all the simulations, which establishes a common framework in the comparison between algorithms.

Figures \ref{fig:random_case1} -- \ref{fig:random_case5} illustrate the reconstructed images and contribution vectors obtained by each algorithm when executed for $2$ hours. The results clearly demonstrate that prior-informed algorithms yield a more faithful reconstruction of the unknowns of \eqref{eq:deconvolution}, where the edge-promoting and sparsity priors help identify the edges in the image more accurately and recover the sparse nature of the contribution vector. For example, when using total variation regularisation for the image and $\ell_1$ regularisation for the contribution vector, the relative errors between the reconstructed variables and its exact counterparts are of the order of $10^{-3}$. Interestingly, when no sparsity prior is incorporated for the contribution vector, even though the reconstruction quality is slightly better than when no regularisation at all is considered, the algorithms do not converge to the actual solution.

\begin{figure}
    \centering
    \subfloat[No regularisation \label{fig:random_conv_case1}]{
        \includegraphics[width=0.3\textwidth]{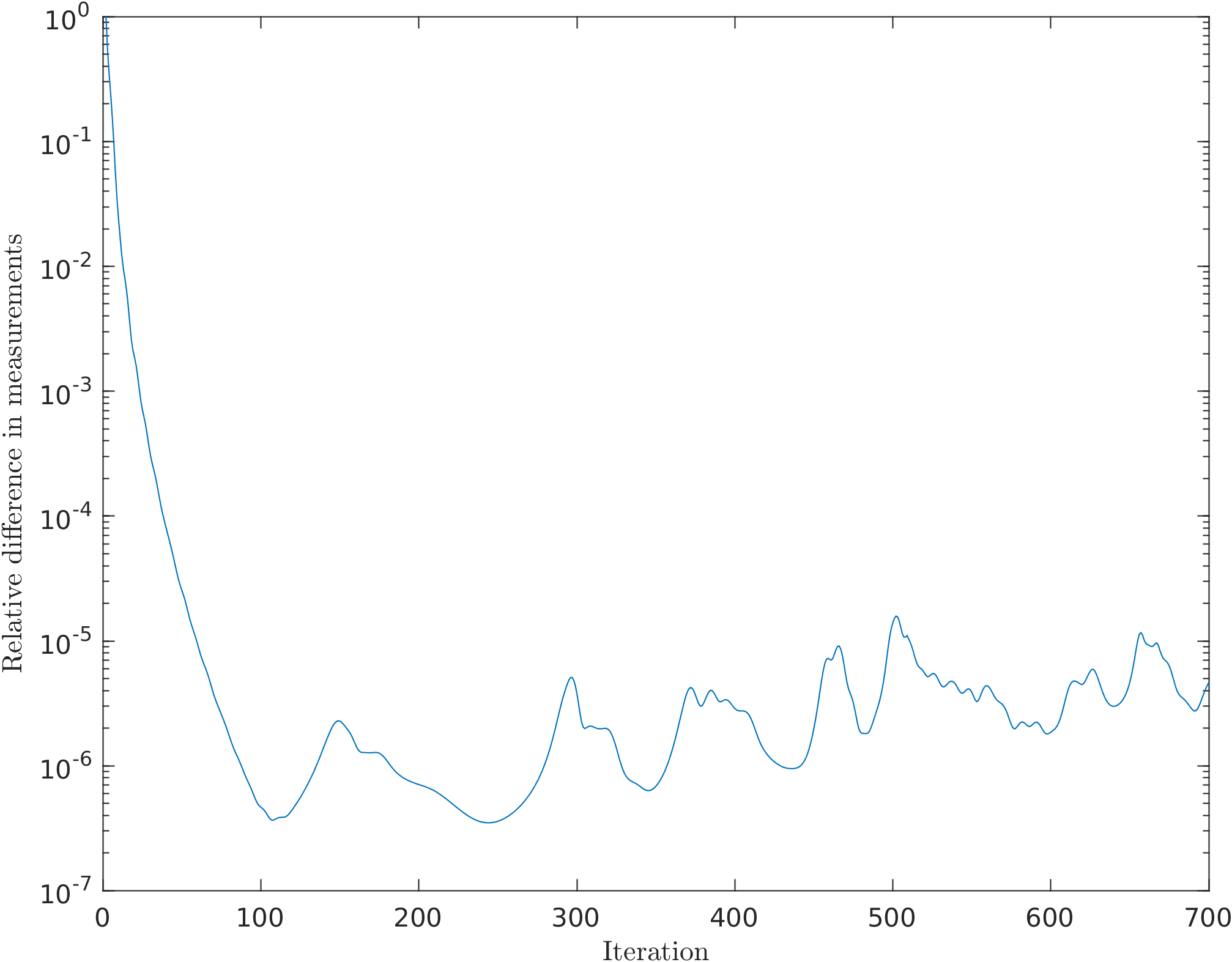}
    }
    \hfill
    \subfloat[TV regularisation on $x$ \label{fig:random_conv_case2}]{
        \includegraphics[width=0.3\textwidth]{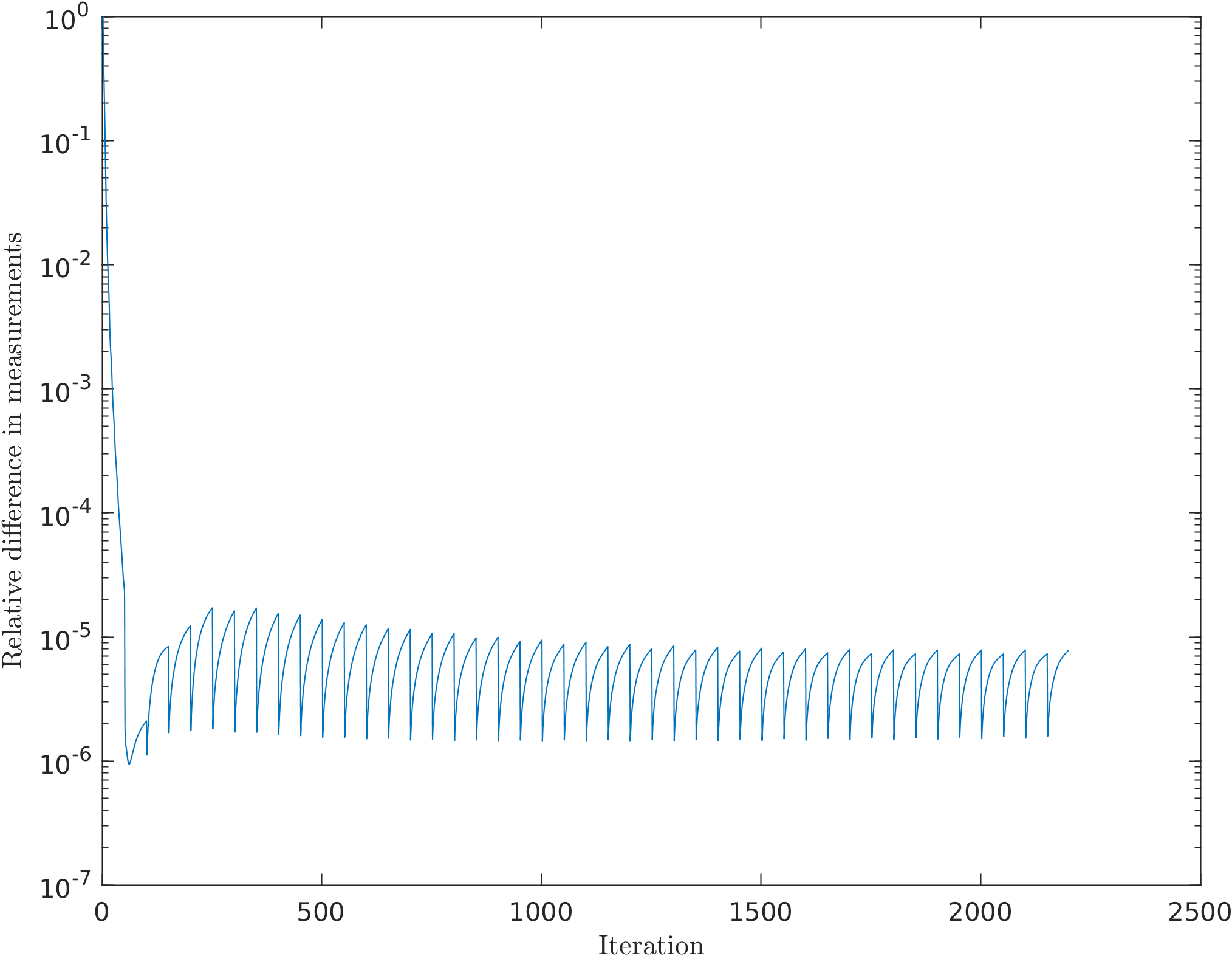}
    }
    \hfill
    \subfloat[TV reg. ($x$) and $\ell_1$ reg. ($y$) \label{fig:random_conv_case3}]{
        \includegraphics[width=0.3\textwidth]{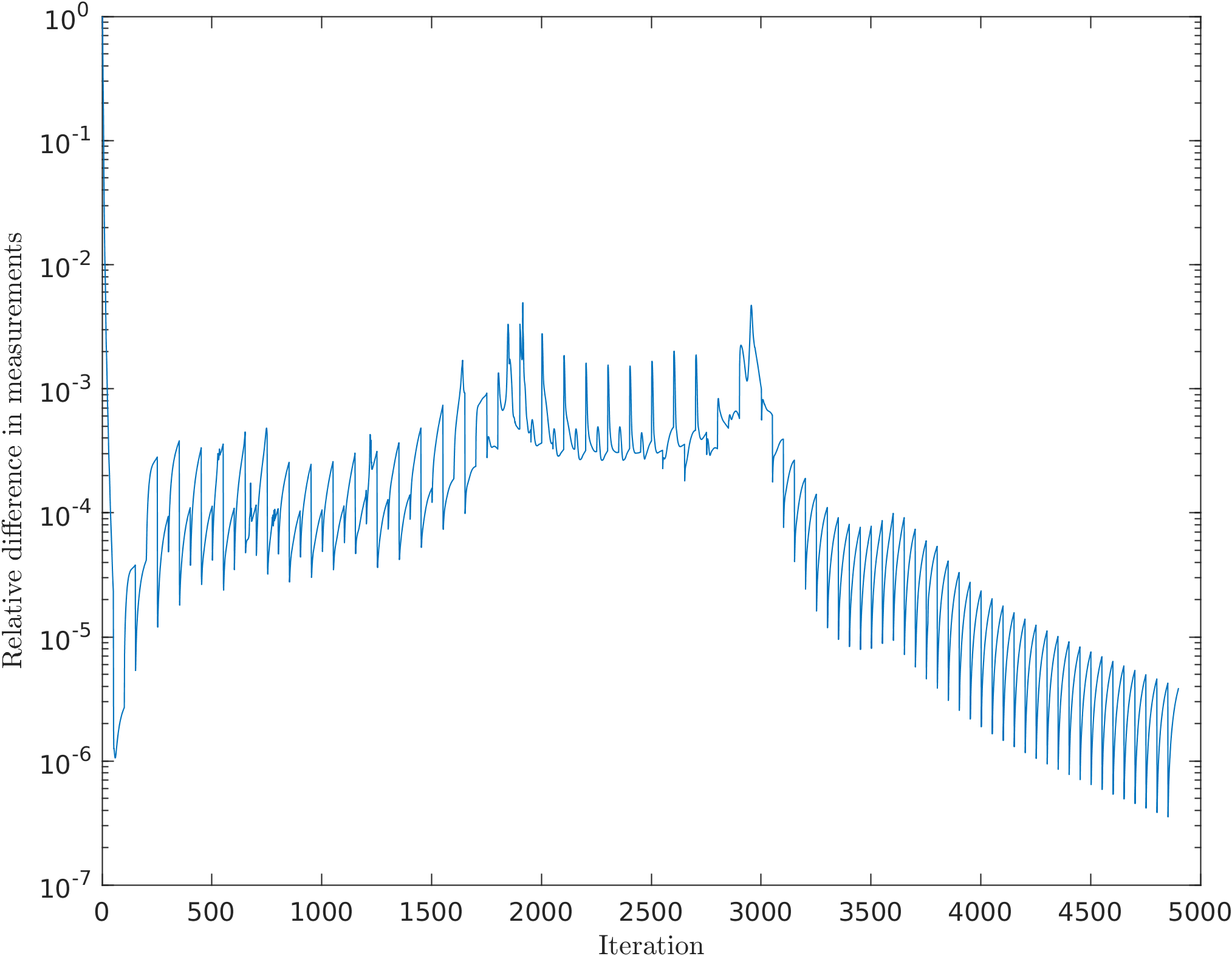}
    } \\
    \hfill
    \subfloat[PM regularisation on $x$ \label{fig:random_conv_case4}]{
        \includegraphics[width=0.3\textwidth]{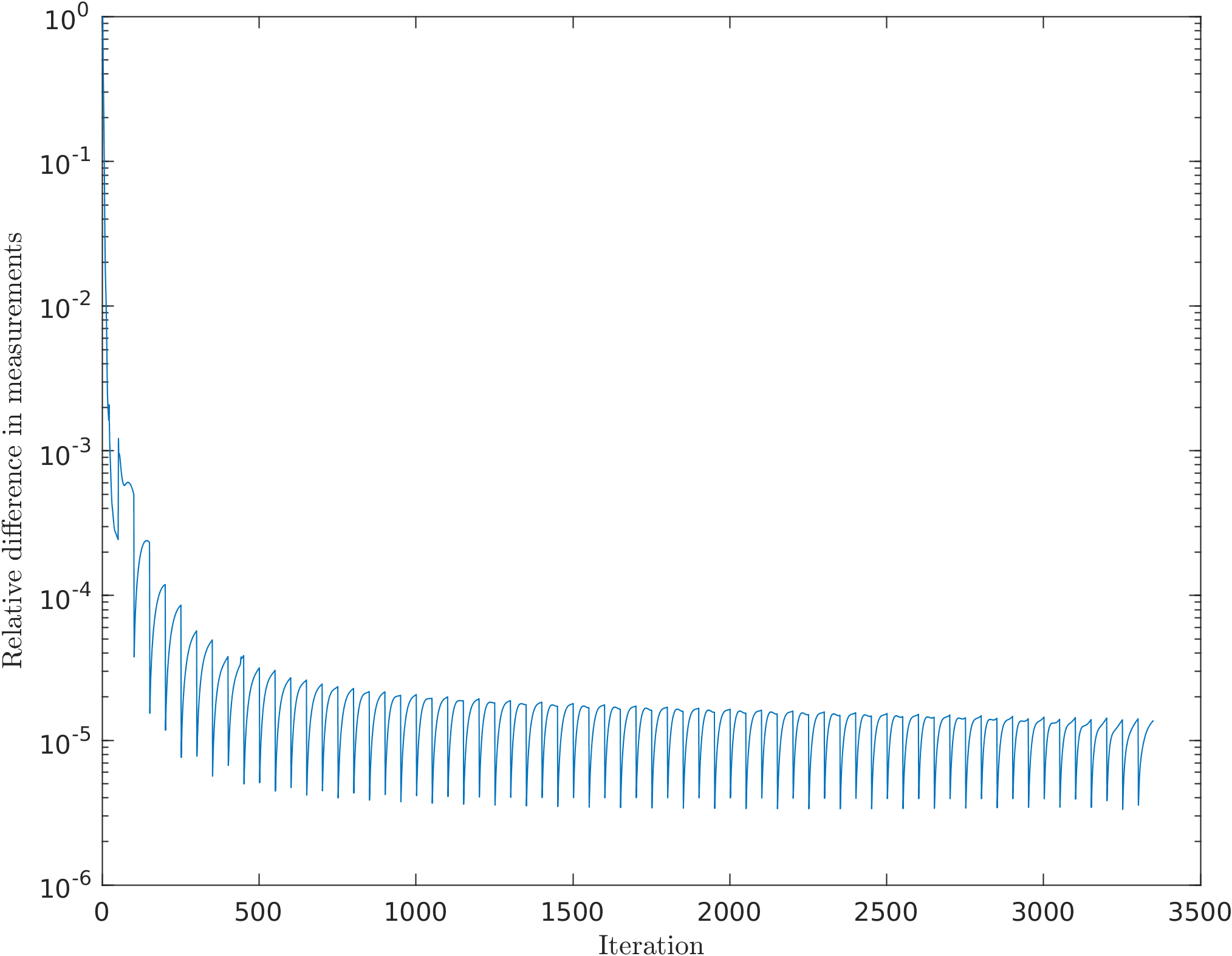}
    }
    \hspace{4mm}
    \subfloat[PM reg. ($x$) and $\ell_1$ reg. ($y$) \label{fig:random_conv_case5}]{
        \includegraphics[width=0.3\textwidth]{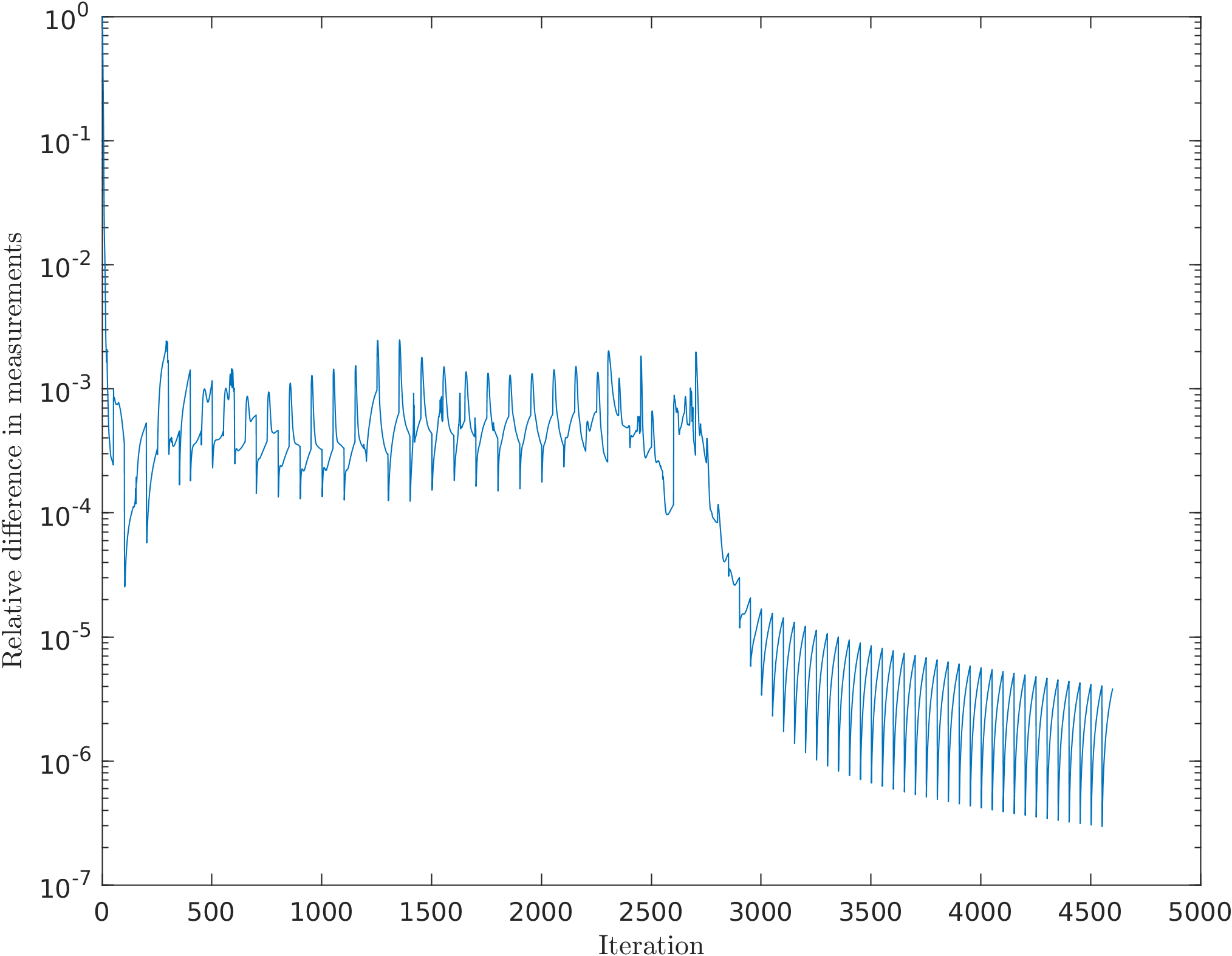}
    }
    \hfill \null
    \caption{Original and reconstructed variables obtained using tensor-free proximal algorithms and different prior knowledge to solve a two-dimensional blind deconvolution problem.}
    \label{fig:random_conv}
\end{figure}

In order to study the path the iterates take towards the optimal solution, we measure the relative difference in norm between the application of the operator $\tilde{\mathcal{B}}$ to two consecutive iterates. Figure \ref{fig:random_conv} plots the evolution of such a quantity throughout the whole process. Despite the overall decreasing tend after a sufficient number of iterations, during which the algorithm is still stabilising, a similar pattern can be observed every $50$ iterations, producing noticeable jumps in the plots. This jumps occur exactly when the topologies of the inner product spaces are updated and the momentum parameter in FISTA is restarted. Although the convergence is not always decreasing and may suffer instabilities, a clever choice of the parameters can indeed produce algorithms that converge to the correct solution.

In many applications, due to the mismatch between the continuous physical model and its discrete numerical approximation, and potentially also to reduce the computational complexity of the algorithms, the inverse problem is typically solved in a coarser grid than that on which measurements are taken. Hence, in order to test the robustness of prior-informed tensor-free methods, we now solve the problem in a~$30\times30$ grid and later on interpolate the results into the finer $100\times100$ grid, where it can be compared to the original image. This significant reduction in the number of degrees of freedom of the problem should be reflected in the total computation time required for the algorithm to find a solution.

However, the randomly generated kernels in Figure \ref{fig:random_kernels} are highly non-smooth, which is an essential requirement for the interpolation step to yield a low error. Instead, we now transform the same image using a collection $\{K_i\}_{i\,=1}^{8}\subset\mathbb{R}^{15\times 15}$ of different Mexican hat filters with different variance \cite{addison_illustrated_2017}, while considering the same contribution vector $y$ as in the previous example. The collection of Mexican hat filters and the noisy filtered image are depicted in Figure \ref{fig:random_data}. The same prior-informed algorithms are now used to solve this new problem, where we fix the initial step size $\tau_0 = 0.95 / L \approx 0.0150$, where $L$ is the Lipschitz constant of the gradient of the data fidelity function, estimated numerically in our code, and the regularisation parameter, which is set to either~$\alpha = 1$ or $\alpha = 25$ depending on whether total variation or Perona-Malik regularisation is employed.

\begin{figure}
    \centering
    \subfloat[Original image and contribution vector]{
        \includegraphics[width=0.47\textwidth]{original_deconvolution.png}
    }
    \hfill
    \subfloat[No regularisation \label{fig:mexican_case1}]{
        \includegraphics[width=0.47\textwidth]{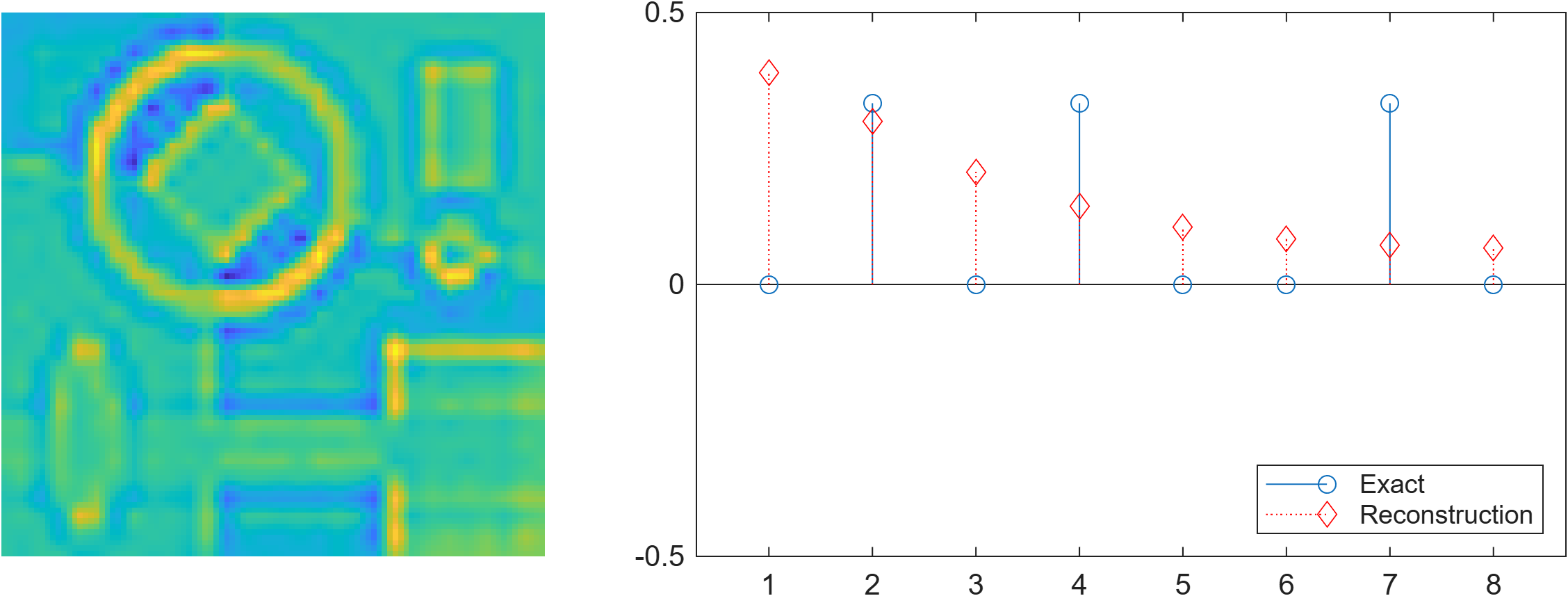}
    }
    \hfill
    \subfloat[TV regularisation on $x$ \label{fig:mexican_case2}]{
        \includegraphics[width=0.47\textwidth]{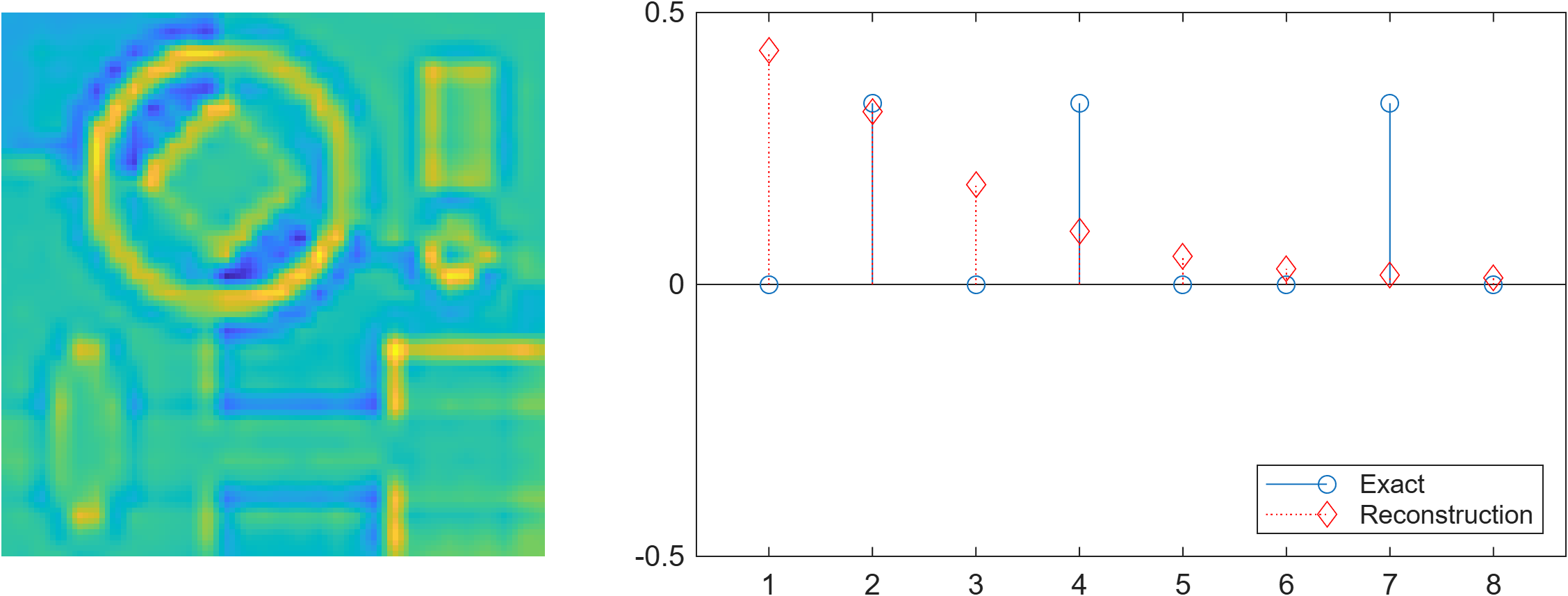}
    }
    \hfill
    \subfloat[TV regularisation and $\ell_1$ regularisation \label{fig:mexican_case3}]{
        \includegraphics[width=0.47\textwidth]{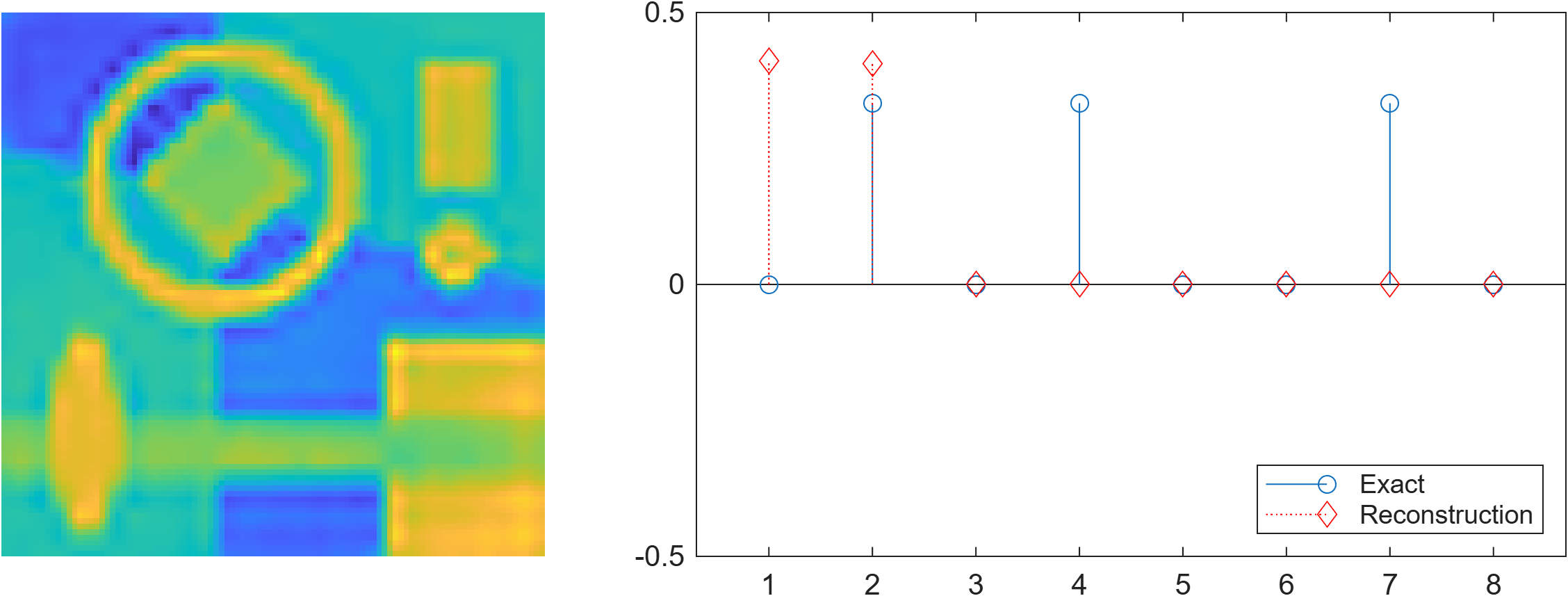}
    }
    \hfill
    \subfloat[PM regularisation on $x$ \label{fig:mexican_case4}]{
        \includegraphics[width=0.47\textwidth]{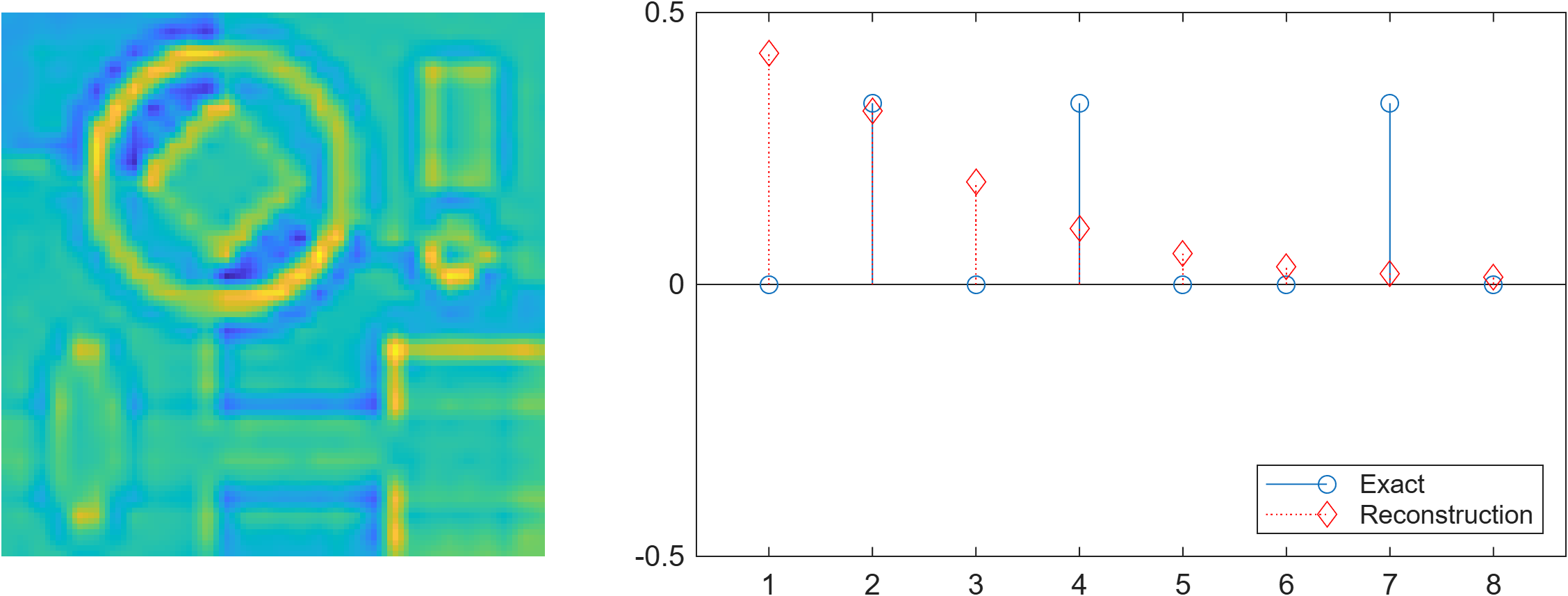}
    }
    \hfill
    \subfloat[PM regularisation and $\ell_1$ regularisation ($y$) \label{fig:mexican_case5}]{
        \includegraphics[width=0.47\textwidth]{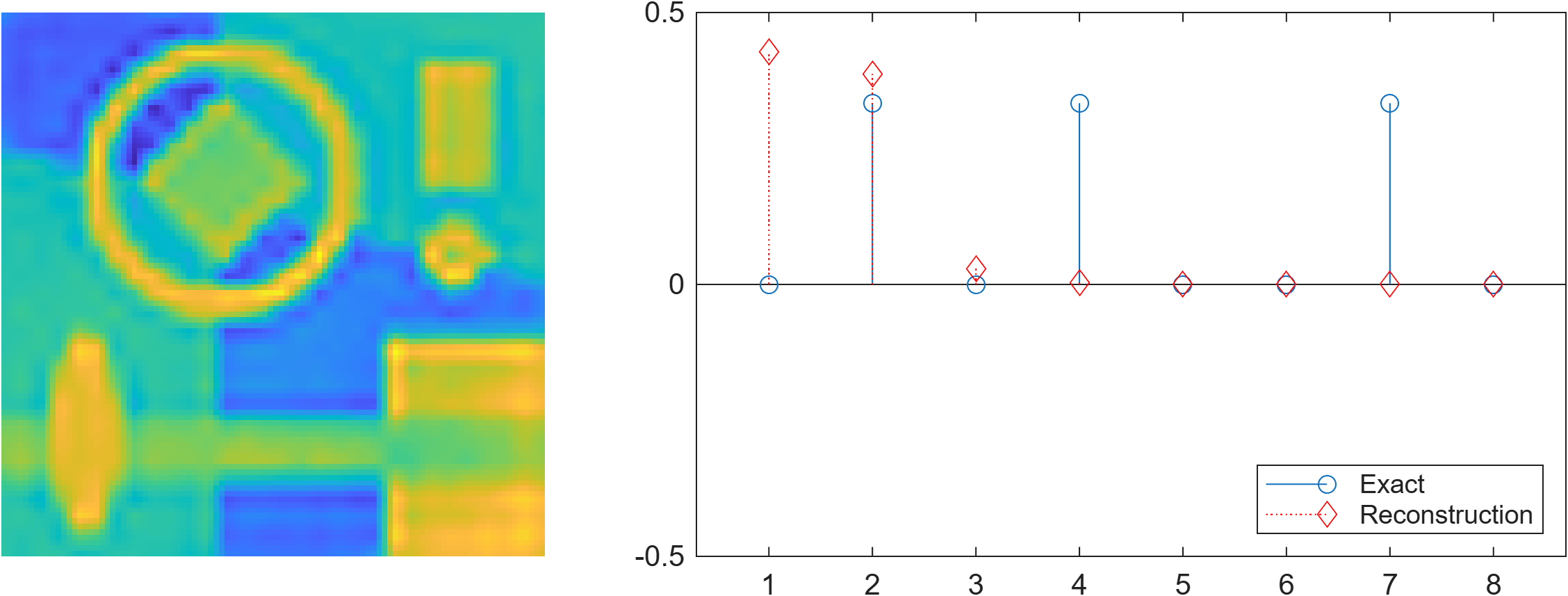}
    } \vspace{1mm}
    \caption{Original and reconstructed variables obtained using different prior-informed tensor-free algorithms to solve a two-dimensional blind deconvolution problem.}
    \label{fig:mexican}
\end{figure}

Figures \ref{fig:mexican_case1} -- \ref{fig:mexican_case5} illustrate the reconstructed images and contribution vectors obtained by each algorithm when executed for $60$ seconds. It can be observed that incorporating an edge-promoting prior for the image and a sparsity prior for the contribution vector leads to an improvement in the image's reconstruction quality, allowing the different piecewise constant regions to be clearly distinguished. In fact, the reconstruction error is now primarily originated by the interpolation between the finer and coarser grids. Such an error is inherent to the problem formulation and experimental setup, and hence, it cannot be mitigated by our algorithms.

Interestingly, when no sparsity is imposed on the contribution vector and only edge-promoting priors are incorporated for the image, the algorithm completely fails to recover the underlying image. The reconstructed image in such cases resembles that obtained when no prior information at all is assumed. It is also worth noting that all methods now struggle to accurately reconstruct the contribution vector $y$. Although incorporating a sparsity prior appears to recover its sparse structure, the reconstruction is still far from accurate. This can presumably be explained by the fact that all Mexican hat filters in the collection have a similar effect on the original image, regardless of their variance, making it difficult for the algorithm to distinguish between them.


\subsection{Diffuse Optical Tomography with Forward-Model Uncertainties} \label{sec:dot}

As an application, this section discusses how a tensor-free FISTA can be developed to solve a problem in DOT \cite{arridge_opticaL_1999, gibson_recent_2005, nissila_diffuse_2005} and how the prior information can be incorporated in the algorithm to produce better reconstructions. In particular, we focus on the reconstruction of the change in the absorption coefficient inside the brain caused by haemodynamic flow due to brain activity. We tackle the imaging problem in a neonatal head using an atlas-based model, which differs from the true anatomy of the studied neonate, together with simulated measurements generated for each of segmented neonate anatomies comprising the atlas \cite{hakula_bilinear_2026}.

\subsubsection{Formulation of the Problem} \label{sec:dot_formulation}  The discussion in this section follows that by Hakula et al. in \cite{hakula_bilinear_2026}. The imaging problem we aim to solve corresponds to a linear inverse problem of the form $Ax = b^\delta$, where $A\in\mathbb{R}^{M\times N_1}$ is the forward model, $x\in\mathbb{R}^{N_1}$ denotes the vector of unknown changes in the absorption coefficient, and $b^\delta\in\mathbb{R}^M$ stores measurement data, possibly corrupted by noise. Assuming that $A$ is not accurately known, but instead, a set of potential forward operators $\{A_i\}$ is given corresponding to each of the individuals comprising the atlas, one can perform principal component analysis and represent $A$ by
\begin{equation} \label{eq:pca}
    A(y) \approx A_0 + \sum_{i=1}^{N_2} y_i V_i \:,
\end{equation}
where $A_0\in\mathbb{R}^{M\times N_1}$ denotes the average over all potential forward operator candidates and $\{V_i\}\subset\mathbb{R}^{M\times N_1}$ denotes the set of basis matrices. Here, the vector $y\in\mathbb{R}^{N_2}$ denotes the unknown coefficients characterising the uncertainties of the forward model. Using the representation \eqref{eq:pca} of the forward operator, the imaging problem can be reformulated as an inverse problem of the form
\begin{equation} \label{eq:dot_inverse_problem}
    A_0 x + \sum_{i=1}^{N_2} y_i V_i x = b^\delta \:.
\end{equation}
Note that the left-hand side of \eqref{eq:dot_inverse_problem} is linear in $x$, but only affine in $y$. Nevertheless, defining the new variable $\hat{y} := (y_1,\dots,y_{N_2},1)^T \in\mathbb{R}^{N_2+1}$, problem \eqref{eq:dot_inverse_problem} can be equivalently formulated as a bilinear inverse problem of the form
\begin{equation} \label{eq:dot_bilinear}
    \mathcal{B}(x,\hat{y}) = b^\delta \:, \quad\text{with } \mathcal{B}(x,\hat{y}) := \hat{y}_{N_2+1} A_0x + \sum_{i=1}^{N_2} \hat{y}_i V_i x \:,
\end{equation}
where $\mathcal{B}:\mathbb{R}^{N_1} \times \mathbb{R}^{N_2+1}\to\mathbb{R}^M$ is a bilinear operator. Using tensorial lifting, one can define the rank-one lifted variable
\begin{equation}
    w := x\Tilde{y}^T = \begin{bmatrix}
        \:\:y_1x & y_2x & \dots & y_{N_2}x & x\:\:
    \end{bmatrix} \in \mathbb{R}^{N_1\times(N_2+1)} \:,
\end{equation}
and identify the bilinear operator $\mathcal{B}$ of the bilinear inverse problem \eqref{eq:dot_bilinear} with the linear operator $\tilde{\mathcal{B}}: \mathbb{R}^{N_1\times(N_2+1)}\to\mathbb{R}^M$ (see Proposition \ref{prop:univprop}) given by
\begin{equation}
    \Tilde{\mathcal{B}}(w) := A_0w_{N_2+1} + \sum_{i=1}^{N_2} V_i w_i \:,
\end{equation}
where $w_i$ denotes the $i^\text{th}$ column of the matrix $w$.

In practice, the measurement data $b^\delta$ may be corrupted by noise, which is assumed to be normally distributed with covariance matrix $\Gamma_1$. Moreover, the unknowns $x$ and $y$ are assumed to follow a normal distribution given by $\mathcal{N}(0,\Gamma_x)$ and $\mathcal{N}(0,\Gamma_y)$, respectively. Consequently, the variable $\hat{y}$ follows a normal distribution $\mathcal{N}(0,\hat{\Gamma}_y)$, where $\hat{\Gamma}_y$ is a block matrix defined as
\begin{equation}
    \hat{\Gamma}_y := \begin{bmatrix}
        \:\Gamma_y & 0\: \\ \:0 & 1\:
    \end{bmatrix} \:.
\end{equation}
In this way, the optimisation problem to be solved is of the form
\begin{equation} \label{eq:regularised_dot}
    \min\quad \frac{1}{2} \lVert \Tilde{\mathcal{B}}(w) - b^\delta \rVert_{\Gamma_1^{-1}}^2 + \alpha \lVert w \rVert_{\pi(\Gamma_x^{-1},\,\hat{\Gamma}_y^{-1})} \:,
\end{equation}
where the prior knowledge regarding the Gaussian structure of the Hilbert spaces of~$x$ and $y$ has already been incorporated into the projective norm regularisation term as discussed in Section \ref{sec:gaussian_priors}. The solutions $x^*$ and $y^*$ to the bilinear inverse problem can be obtained from the left and right singular vectors associated to the dominant singular value of the optimal solution $w^*$ to \eqref{eq:regularised_dot}. Nonetheless, since $\hat{y}_{N_2+1} = 1$, this reconstruction can be obtained without the scaling ambiguity typically associated to the solution of bilinear inverse problems.

In order to develop a tensor-free method to solve \eqref{eq:regularised_dot}, recall that the iterates are not computed explicitly but estimated using partial SVDs. Therefore, given the SVD
\begin{equation}
    w^{(n)} = \sum_{k=1}^{R} \sigma_k u_k v_k^T
\end{equation}
of the rank-$R$ matrix $w^{(n)}\in\mathbb{R}^{N_1\times(N_2+1)}$, the operator $\tilde{B}$ can be applied to it as
\begin{subequations}
\begin{align}
    \Tilde{\mathcal{B}}(w) & = \sum_{k=1}^R \sigma_k A_0(u_kv_k^T)_{N_2+1} + \sum_{i=1}^{N_2} V_i (u_kv_k^T)_i \label{eq:dot_B} \\
    & = \sum_{k=1}^R \sigma_k \left( v_{N_2+1,k} A_0 + \sum_{i=1}^{N_2} v_{i,k} A_i \right) u_k \:. \label{eq:dot_tensorfree_B}
\end{align}
\end{subequations}
Moreover, using the definition, the adjoint operator $\tilde{\mathcal{B}}^*:\mathbb{R}^M\to\mathbb{R}^{N_1\times(N_2+1)}$ with respect to the Frobenius and Euclidean inner products is given by
\begin{equation}
    \Tilde{\mathcal{B}}^*(z) = \begin{bmatrix}
        \:\:V_1^Tz & V_2^Tz & \dots & V_{N_2}^Tz & A_0^T z\:\:
    \end{bmatrix} \:,
\end{equation}
Consequently, its left- and right-hand actions can be expressed as \vspace{-1mm}
\begin{gather}
    \Tilde{\mathcal{B}}^*(z) \, e = \sum_{i=1}^{N_2} e_i V_i^T z + e_{N_2+1} A_0^T z \:, \\[1mm]
    \big[\Tilde{\mathcal{B}}^*(z)\big]^T \, f = \begin{bmatrix}
        \:\:f^TV_1^Tz & f^TV_2^Tz & \dots & f^TV_{N_2}^Tz & f^TA_0^Tz\:\:
    \end{bmatrix}^T \:,
\end{gather} \vspace{-2mm} \\
\noindent where $e\in\mathbb{R}^{N_2+1}$ and $f\in\mathbb{R}^{N_1}$ are arbitrary vectors.

\begin{remark}
    Even though the proper tensor-free manner of applying the operator~$\tilde{\mathcal{B}}$ to the iterates in FISTA is as given by \eqref{eq:dot_tensorfree_B}, in our numerical simulations we directly apply the linear operator $\tilde{\mathcal{B}}$ to the rank-one tensors $u_kv_k^T$, $k = 1,\dots,R$, namely, as in~\eqref{eq:dot_B}, which are stored temporarily. When memory consumption is not a constraint, this might end up reducing the total computation time, as it is the case in our numerical experiments.
\end{remark}

\subsubsection{Dataset and Experimental Setup} We consider a database developed by University College London in collaboration with the Centre for the Developing Brain at King’s College London~\cite{collins-jones_construction_2021}. This database comprises the head anatomies of $215$ subjects of gestational  ages ranging from $29$ to $44$ weeks, for which DOT measurements are simulated as in \cite{hakula_bilinear_2026}. However, note that the forward model producing the simulated measurements for each individual is different, since there might exist slight differences in the anatomical structure between the subjects. For this reason, the accuracy of the reconstruction algorithm is measured by arbitrarily selecting a reference subject from the database and estimating the change in its absorption coefficient using an atlas-based model of the neonatal head constructed from the forward models of the remaining $214$ individuals in the database.

The problem is formulated on a three-dimensional tetrahedral domain of size $124\times152\times151$ mm representing half of the brain, which is discretised for computational purposes into a regular voxel grid with a spatial resolution of $2$ mm. In this way, the problem variables are represented as three-dimensional tensors of size $62\times76\times76$, where each entry corresponds to a voxel in the discretised domain. Nevertheless, the field of view (FOV), which corresponds to the region that is actually included in the reconstruction, is comprised of $24195$ of these voxels. Moreover, the data was simulated using $210$ source-detector pairs placed on the surface of the neonatal head, yielding log-amplitude and phase shift measurements, that is, $420$ measurements in total. For further details, see Section $6$ in \cite{hakula_bilinear_2026}.

In the context of Section \ref{sec:dot_formulation}, the forward operator $A\in\mathbb{R}^{420\times24915}$ is given by~the Jacobian matrix of the DOT measurements $b\in\mathbb{R}^{420}$ with respect to the changes~in~the absorption coefficients $x\in\mathbb{R}^{24915}$ across the voxels. The measurement data~$b\in~\mathbb{R}^{420}$ was simulated using Monte Carlo eXtreme software \cite{fang_monte_nodate, fang_monte_2009}. Nevertheless, as discussed before, the exact forward operator of the subject of interest is unknown, so the atlas-based model is constructed using the forward operators $\{A_1,\dots,A_{214}\}$ of the remaining neonates comprising the atlas, which are computed using Monte Carlo simulations \cite{hakula_bilinear_2026}. Using principal component analysis, the forward operator in the inverse problem can be approximated as in \eqref{eq:pca}, where $A_0\in\mathbb{R}^{420\times24915}$ is the mean of the Jacobian matrices $\{A_1,\dots,A_{214}\}$ and~$\{V_1,\dots,V_{426}\} \subset \mathbb{R}^{420\times24915}$ are the considered principal components, which were determined in the Frobenius topology by considering all measurements. The coefficients $y\in\mathbb{R}^{426}$ of the principal components now become an additional variable of the problem and are to be estimated simultaneously to the change in the absorption coefficients $x$.

The covariance matrices of the variables $x$ and $y$ need to be constructed accordingly to incorporate all prior knowledge into the algorithm. In order to promote the smoothness of the absorption coefficients, the covariance between voxels is assumed to decrease exponentially with their separation, which allows us to construct the matrix $\Gamma_x\in\mathbb{R}^{24915\times24915}$. On the other hand, the covariance matrix $\Gamma_y\in\mathbb{R}^{426\times426}$ is estimated from the principal component reconstruction of the forward operator of the subjects in the dataset. For further details, see Sections~$6.2$ to $6.5$ in \cite{hakula_bilinear_2026}.

\subsubsection{Incorporating Edge-Promoting and Sparsity Priors} In order to account for edge-promoting and sparsity priors in the algorithm, the weight matrices~$H_1$ and $H_2$ need to be updated accordingly. These matrices depend, however, on the variables themselves, which we estimate in each update using the optimal solution to the previous optimisation subprocess in the outer loop, as discussed in Sections \ref{sec:edge_promoting_priors} and~\ref{sec:sparsity_priors}. While we here describe the update in the Hilbert-space geometry in $H_1$ assuming a total variation prior in the change in absorption coefficients, the Perona-Malik and sparsity priors can be incorporated into the algorithm in a similar way. Also, similar priors regarding the other variable $y$ can also be taken into account.

In every update, the left singular vector corresponding to the dominant singular value of the previous iterate is considered to be an estimate of the change in absorption coefficients in the FOV. This vector~$x^*\in\mathbb{R}^{24915}$ is then translated into the three-dimensional voxel grid and vectorised, corresponding to a vector $\hat{x}^*\in\mathbb{R}^{358112}$. In this domain, we can compute the matrix $H(\hat{x}^*) = D^T W(\hat{x}^*) D \in \mathbb{R}^{358112\times358112}$, where $D$ is a finite difference matrix corresponding to the gradient and $W(x)$ is computed as in \eqref{eq:TV_matrix}. In order to transform this matrix back to the FOV, we consider the linear operator $M\in\mathbb{R}^{24915\times358112}$ which transforms variables from the three-dimensional voxel grid into the FOV by keeping only those components. In this way, the updated weight matrix is given by $H_1^\text{new} = M^T H(\hat{x}^*) M \in \mathbb{R}^{24915\times24915}$, which can be used in the subsequent optimisation subprocess.

\subsubsection{Gaussian-Prior Diffuse Optical Tomography}

Consider a problem in DOT in which the forward model is not accurately known, as described in Section \ref{sec:dot}. In particular, we aim to solve a bilinear inverse problem of the form \eqref{eq:dot_bilinear}, where the unknowns $x\in\mathbb{R}^{24915}$ and $y\in\mathbb{R}^{426}$ correspond respectively to the change in absorption coefficient and contribution vector of the basis matrices in the forward model. These unknowns are assumed to follow a Gaussian prior with known covariance matrices $\Gamma_x$ and $\Gamma_y$, respectively. Moreover, the measurement data~$b\in\mathbb{R}^{420}$ is assumed to have been corrupted by white noise with covariance matrix $\Gamma_1$. For the exact definitions for the covariance matrices, see Sections $6.2$--$6.4$ in \cite{hakula_bilinear_2026}.

In order to characterise the performance of prior-informed tensor-free algorithms, we compare the obtained reconstructions with those obtained by first assuming the exact forward model of the subject of study is known, thus comprising the best solution we can aim for, and a naive reconstruction, and secondly, by naively assuming that the forward model of the subject of study is an average of the forward models of the subjects in the atlas. We will refer to these two baseline cases as the reference and mean reconstructions, respectively.

\begin{figure}
    \centering
    \includegraphics[width=0.5\linewidth]{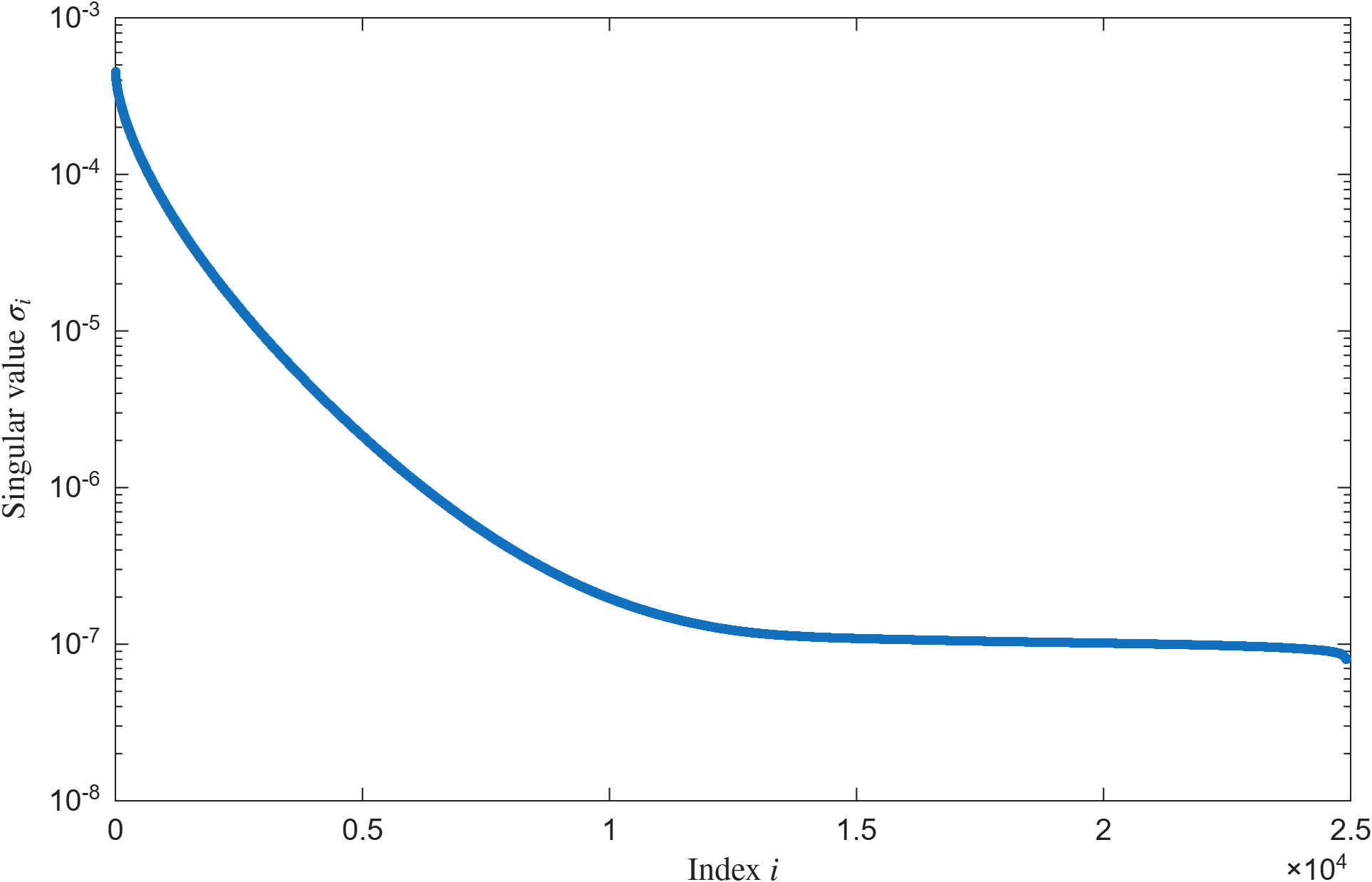}
    \caption{Singular values of the covariance matrix $\Gamma_x$.}
    \label{fig:cov_sing}
\end{figure}

Let us first tackle the problem using a tensor-free FISTA which incorporates the Gaussian prior knowledge on the unknowns. If we plot the singular values of the covariance matrix $\Gamma_x$, we observe that they decay exponentially fast, as illustrated in Figure \ref{fig:cov_sing}. For this reason, following the discussion in Section \ref{sec:gaussian_priors_dominant}, a truncated spectral decomposition of the covariance matrix $\Gamma_x$ reduces the computational complexity of the algorithm without significantly altering the prior information encoded in it.

In our numerical experiments, we employ a step size $\tau = 0.95/L \approx 2.77\times10^{-8}$, where $L$ is the Lipschitz constant of the gradient of the data fidelity function, and a regularisation parameter $\alpha = 5\times10^4$. Moreover, the matrices $H_1$ and $H_2$ describing the Hilbert-space geometry of the underlying variables are updated every $50$ iterations using Hilbert space reweighting with a reweighting parameter $\lambda = 0.25$. When applying singular value thresholding, the SVDs are computed using the probabilistic algorithm described in Appendix \ref{app:rsvd} with an oversampling parameter~$p = 5$ and allowing the rank of consecutive iterates to increase by at most $1$, ensuring the rank of the iterates to stay low at all stages.

As a stopping criterion, we stop the algorithm and return the current estimates when the relative difference in norm between the two last iterates in any of the inner loops is less than a specific tolerance, which we have set to~$\texttt{tol} = 10^{-5}$. In other words, the algorithm is stopped when
\begin{equation}
    \frac{\lVert \tilde{\mathcal{B}}(w) - \tilde{\mathcal{B}}(w_\text{pre}) \rVert_2}{\lVert \tilde{\mathcal{B}}(w) \rVert_2} < 10^{-5}
\end{equation}
where $w$ and $w_\text{pre}$ denote the two last iterates in the inner loop. In this way, we circumvent a problem imposed by the sudden drops in the above quantity when updating the topology (see Figure \ref{fig:random_conv}) and only assume the algorithm has converged when the two most recent iterates within each inner loop, which share the same fixed topology, are sufficiently close.

\begin{figure}
    \centering
    \hfill
    \subfloat[\label{fig:true98}]{
        \includegraphics[height=0.25\textwidth]{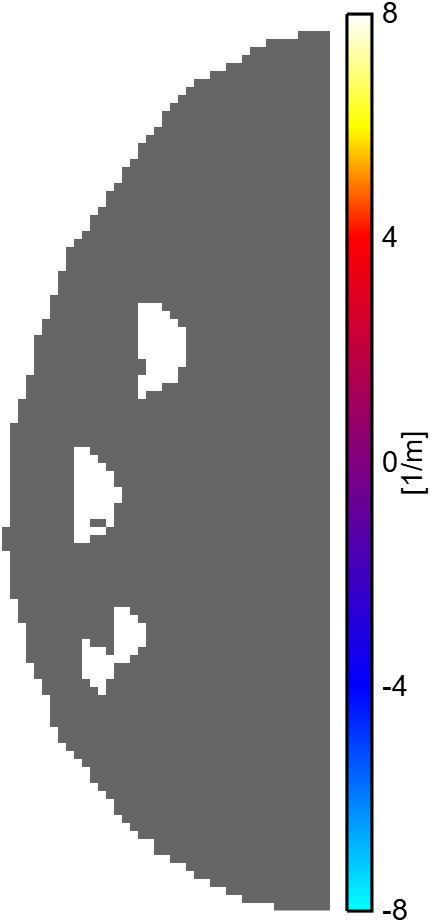}
    }
    \hfill
    \subfloat[\label{fig:reference98}]{
        \includegraphics[height=0.25\textwidth]{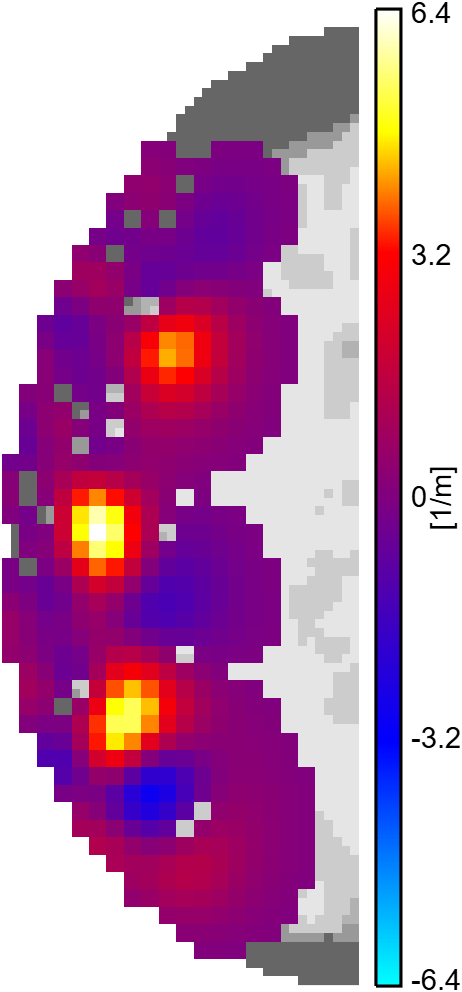}
    }
    \hfill
    \subfloat[\label{fig:mean98}]{
        \includegraphics[height=0.25\textwidth]{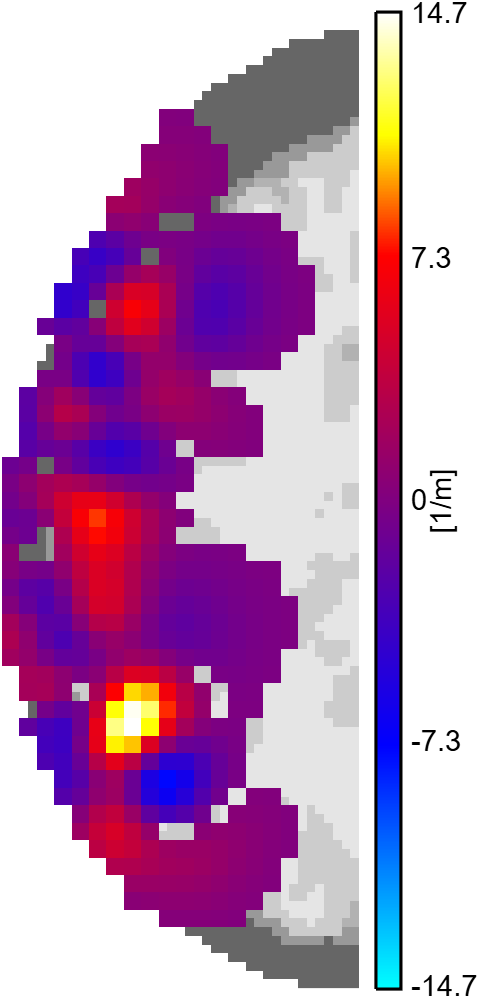}
    }
    \hfill
    \subfloat[\label{fig:full98}]{
        \includegraphics[height=0.25\textwidth]{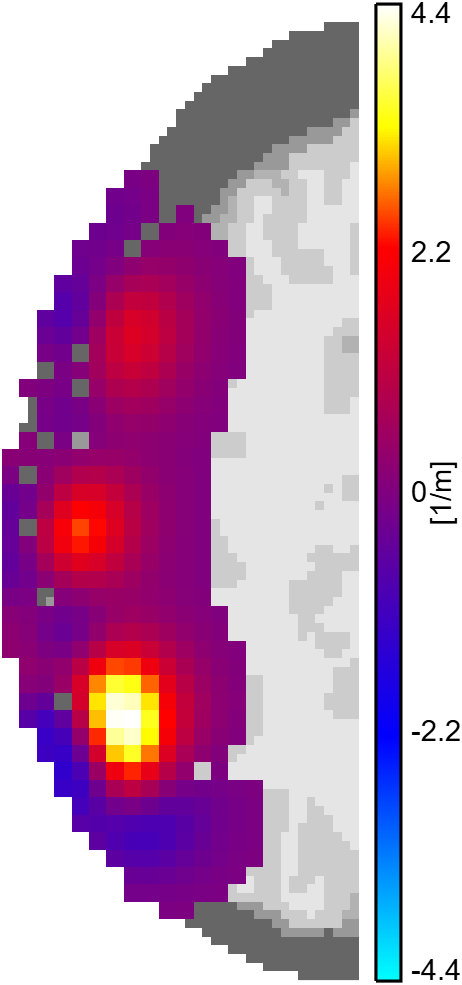}
    }
    \hfill
    \subfloat[\label{fig:eig98}]{
        \includegraphics[height=0.25\textwidth]{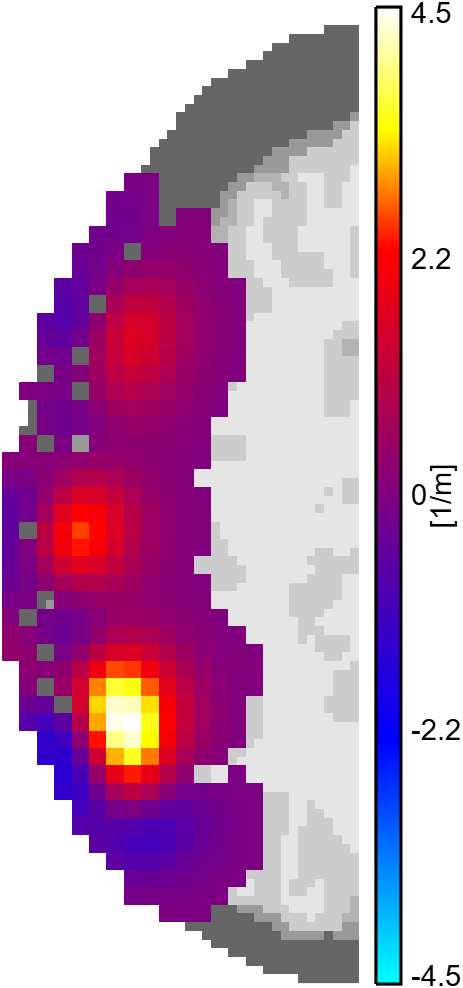}
    }
    \hfill \null
    \caption{Change in the absorption distribution along slice $98$ of the reference subject. See \cite{hakula_bilinear_2026} for more information on the measurement geometry. (a) True inclusions used to simulate the data. (b) Reference reconstruction. (c) Naive reconstruction. (d) Reconstruction obtained via a tensor-free FISTA when employing the full covariance matrix $\Gamma_x$. (e) Reconstruction obtained via a tensor-free FISTA where only the dominant $2000$ singular values of the covariance matrix $\Gamma_x$ are considered.}
    \label{fig:dot_gaussian}
\end{figure}

Figure \ref{fig:dot_gaussian} illustrates the reconstructions obtained along a horizontal slice of the neonatal head when employing first the full covariance matrix and secondly an approximation where only its dominant $2000$ singular values and singular vectors are taken into consideration. For this particular horizontal slice, the tensor-free proximal method achieves a significant reduction in the noise present in the naive reconstruction and localises more accurately the areas where the absorption coefficient changes, which verifies the validity of these methods. Nevertheless, the reference reconstruction gives a better estimate of the shape of these areas, as well as the total magnitude of the change, as we anyway expected. Interestingly, the reconstructions obtained via the tensor-free FISTA can barely be distinguished when considering either the full covariance matrix or a truncation of its first $2000$ singular values and vectors, even though the latter method requires significantly less execution time.

In order to quantify the accuracy of each reconstruction, we compute the root-mean-quare-error (RMSE) and the contrast-to-noise ratio (CNR) with respect to the true inclusions used to simulate the DOT data, as defined in Section $6.6$ in \cite{hakula_bilinear_2026}. Table \ref{tab:eigs} gathers these accuracy scores and the total execution time required by the tensor-free algorithm for different numbers of dominant singular values and vectors retained in the approximation of the covariance matrix $\Gamma_x$. Note that the total computation time also includes the computation of the spectral decomposition of the covariance matrix, except in the last row, where the full covariance matrix is employed directly. For comparison, the RMSE and CNR of the reference reconstruction are $5.93\times10^{-4}$ and $28.50$, respectively, whereas those of the naive reconstruction are $1.22\times10^{-3}$ and~$10.50$, respectively.

\begin{table}
    \vspace{3mm}
    \caption{Accuracy scores and total computation time of a tensor-free FISTA when considering different truncations of the spectral decomposition of $\Gamma_x$.}
    \vspace{2mm}
    \label{tab:eigs}
    \centering
    \begin{tabular}{cccc}
    \midrule
    Number of singular vectors & RMSE & CNR & Computation time ($s$) \\
    \midrule
    $100$ & $1.02\times10^{-3}$ & $8.34$ & $25.36$ \\
    $200$ & $7.67\times10^{-4}$ & $15.05$ & $31.19$ \\
    $500$ & $6.92\times10^{-4}$ & $20.75$ & $62.03$ \\
    $1000$ & $6.94\times10^{-4}$ & $20.89$ & $120.92$ \\
    $2000$ & $6.96\times10^{-4}$ & $20.86$ & $246.59$ \\
    $5000$ & $6.96\times10^{-4}$ & $20.86$ & $941.29$ \\
    $10000$ & $6.96\times10^{-4}$ & $20.86$ & $2759.14$ \\
    $15000$ & $6.96\times10^{-4}$ & $20.86$ & $3214.75$ \\
    $24915$ & $6.96\times10^{-4}$ & $20.86$ & $7306.00$ \\
    \bottomrule
\end{tabular}    
\end{table}

Note that, when a sufficiently large number of singular values and vectors of the covariance matrix are retained, the reconstruction resembles that obtained when considering the full covariance matrix. Nevertheless, the total computation time decreases significantly when not all singular directions are considered in the reconstruction. Interestingly, although the reconstruction when very few singular directions are considered may be inaccurate, the accuracy metrics have been observed to sometimes outperform those computed when considering the full covariance matrix. However, a visual inspection reveals that this apparent improvement is an artefact of how the accuracy measures are computed and do not necessarily reflect a better reconstruction quality. For this reason, from now on, we approximate the covariance matrix $\Gamma_x$ based on its $2000$ dominant eigenvalues and the corresponding eigenvectors. This provides reconstructions that closely resemble that obtained with the full covariance matrix, while considerably reducing the computational cost and execution time.

Motivated by the fact that haemodynamic flow in the brain may be assumed to be more or less homogeneous in different regions of the brain, the changes in absorption coefficients can be assumed to be approximately piecewise constant. In other words, an edge-promoting prior on the variable $x$ can be introduced to improve the reconstruction quality. In a similar way, motivated by the fact that brain activity is typically localised to specific regions depending on the activity being done, we may assume that a large region of brain remains inactive. In other words, a sparsity prior on the variable $x$ might also improve the reconstruction quality. In both cases, instead of using Hilbert space reweighting to update the weight matrices $H_1$ and $H_2$, we dynamically update the matrix $H_1$ as
\begin{equation} \label{eq:H_update_tv}
    H_1^\text{new} = \gamma \left(\Gamma_x^{(2000)}\right)^{-1} + \delta H_\text{TV} + \eta H_{\ell_1} \:,
\end{equation}
where $H_\text{TV}$ and $H_{\ell_1}$ here correspond to the matrices in \eqref{eq:TV_gradient} and \eqref{eq:sparsity_gradient}, respectively, and $\Gamma_x^{(2000)}$ denotes a truncation of the spectral decomposition of the covariance matrix where only the dominant $2000$ singular values and vectors have been retained. The parameters $\gamma,\delta,\eta\geq0$ control the relative weight assigned to the different priors in the reconstruction. Moreover, as in the previous experiments, the updates in topology take place every $50$ iterations of FISTA.

\begin{figure}
    \hfill
    \subfloat[\label{fig:true82}]{
        \includegraphics[height=0.25\textwidth]{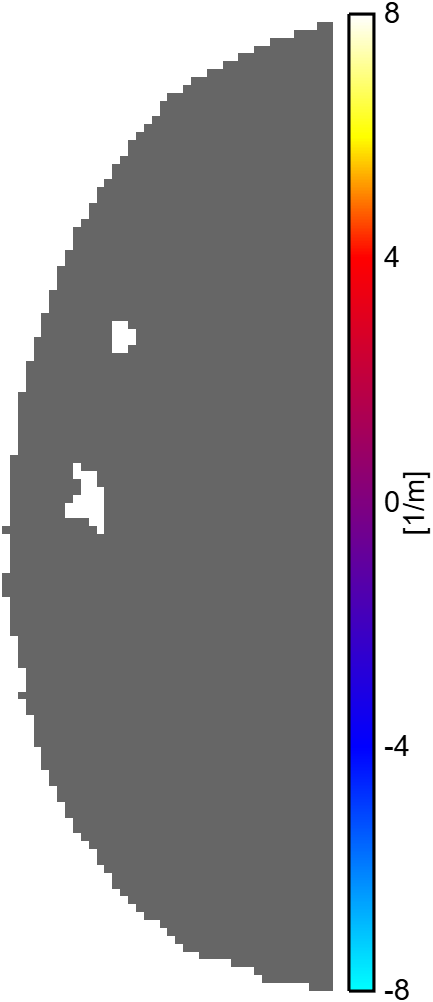}
    }
    \hfill
    \subfloat[\label{fig:reference82}]{
        \includegraphics[height=0.25\textwidth]{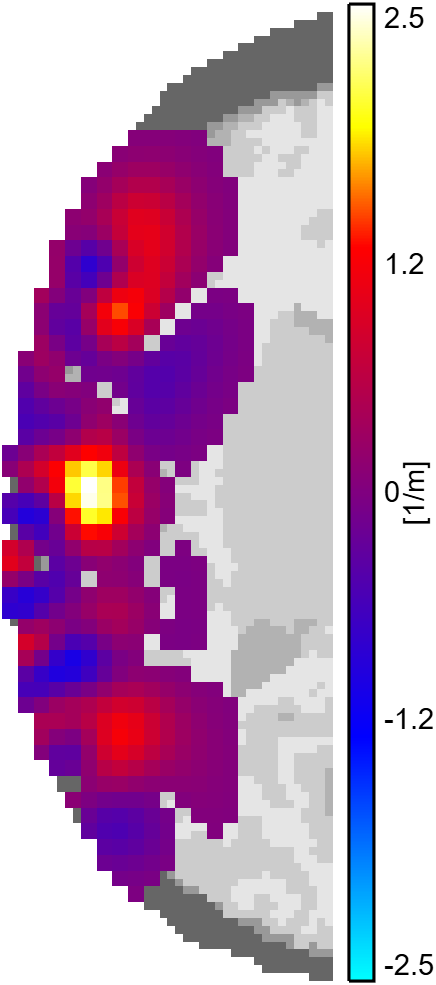}
    }
    \hfill
    \subfloat[\label{fig:mean82}]{
        \includegraphics[height=0.25\textwidth]{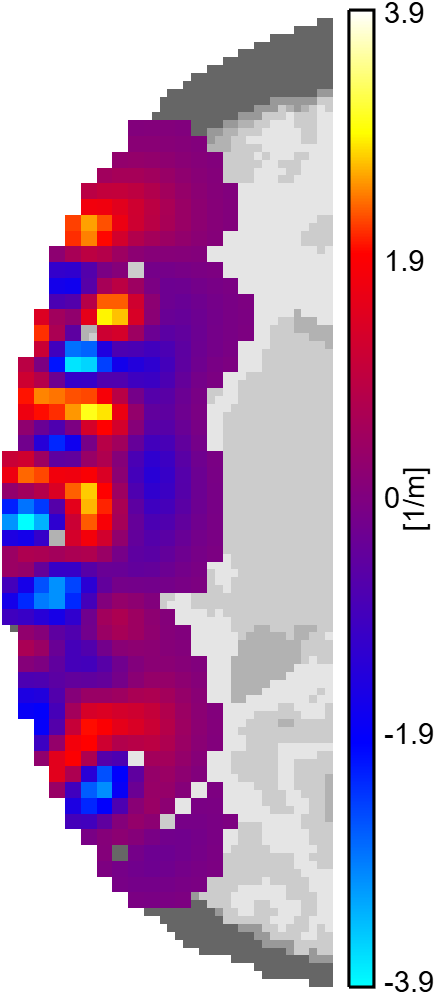}
    }
    \hfill
    \subfloat[\label{fig:eig82}]{
        \includegraphics[height=0.25\textwidth]{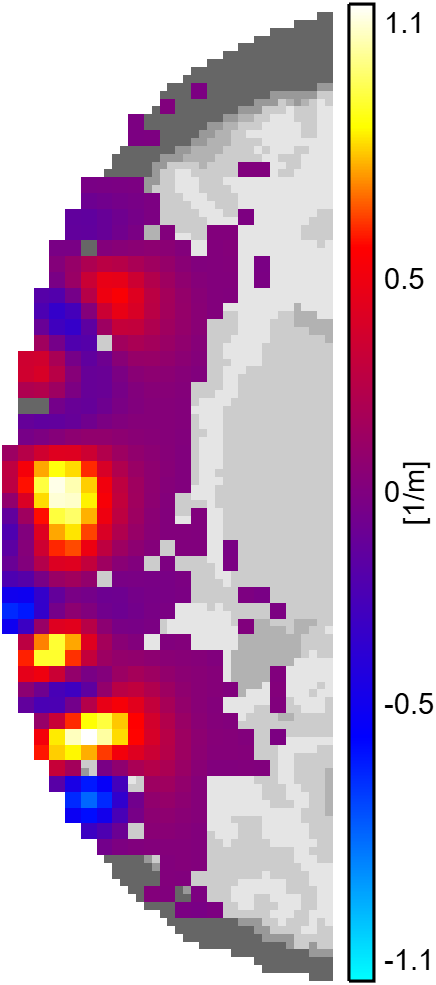}
    }
    \hfill
    \subfloat[Case $1$\label{fig:case182}]{
        \includegraphics[height=0.25\textwidth]{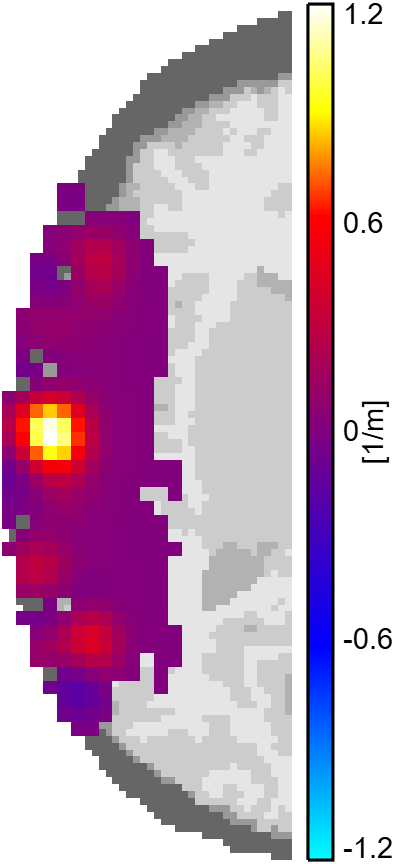}
    }
    \hfill \null \par
    \hfill
    \subfloat[Case $2$\label{fig:case282}]{
        \includegraphics[height=0.25\textwidth]{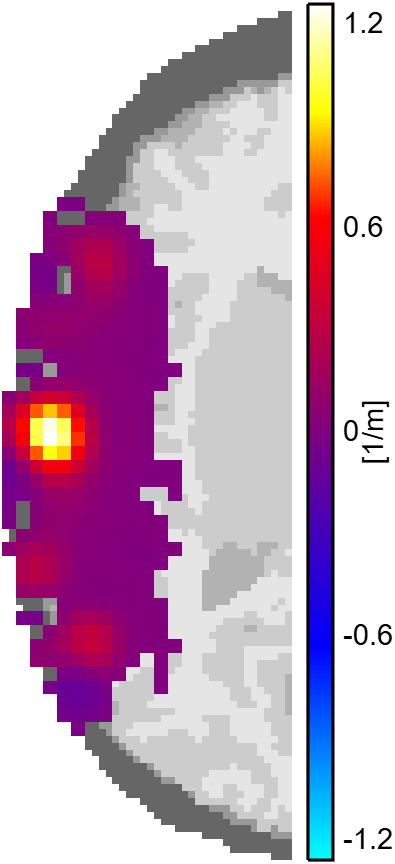}
    }
    \hfill
    \subfloat[Case $3$\label{fig:case382}]{
        \includegraphics[height=0.25\textwidth]{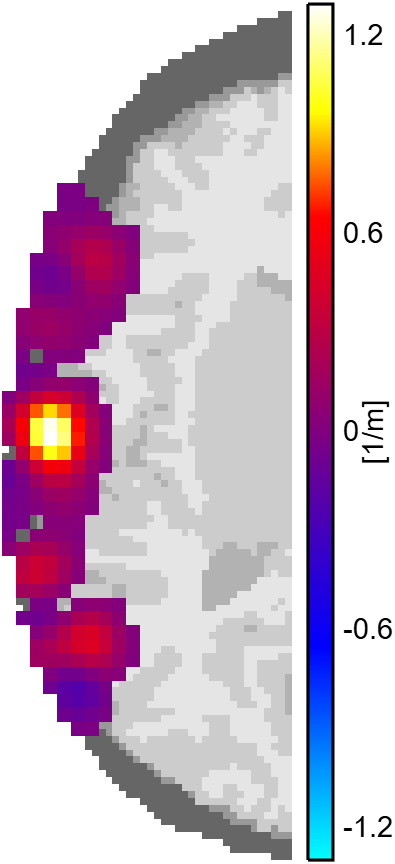}
    }
    \hfill
    \subfloat[Case $4$\label{fig:case482}]{
        \includegraphics[height=0.25\textwidth]{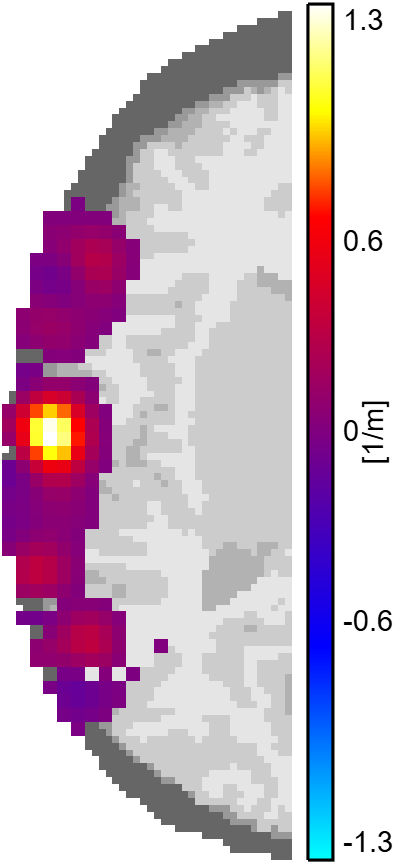}
    }
    \hfill
    \subfloat[Case $5$\label{fig:case582}]{
        \includegraphics[height=0.25\textwidth]{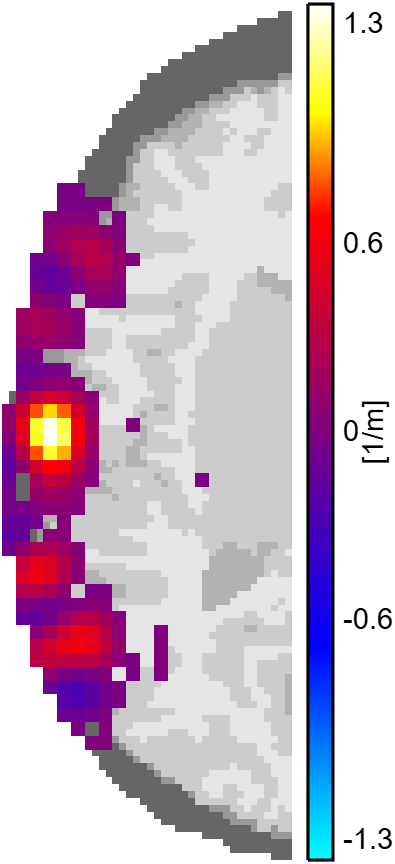}
    }
    \hfill
    \subfloat[Case $6$\label{fig:case682}]{
        \includegraphics[height=0.25\textwidth]{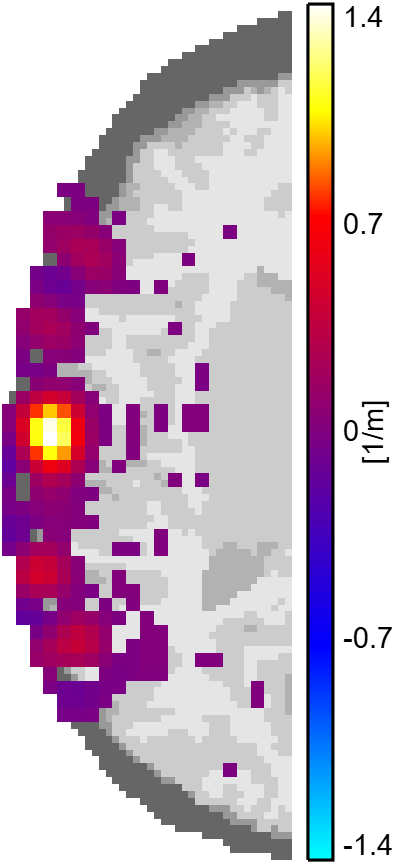}
    }
    \hfill \null
    \caption{Change in the absorption distribution along slice $82$ of the reference subject. (a) True inclusions used to simulate the data. (b) Reference reconstruction. (c) Naive reconstruction. (d) Reconstruction obtained via a tensor-free FISTA where only the dominant $2000$ singular values of the covariance matrix $\Gamma_x$ are considered. (e)--(j) Reconstructions using a tensor-free FISTA with TV regularisation and $\ell_1$ regularisation. See Table \ref{tab:tv} for the details on the different cases.}
    \label{fig:dot_tv}
\end{figure}

Figure \ref{fig:dot_tv} depicts a horizontal slice of the neonatal head along which the reconstructed change in absorption distribution is quite noisy when we only assume a Gaussian prior. Nevertheless, as shown in Figures~\ref{fig:case182} -- \ref{fig:case682}, introducing the prior-informed update~\eqref{eq:H_update_tv} of the weight matrix $H_1$ every $50$ iterations improves the reconstruction considerably. One can observe that, as expected, total variation and sparsity regularisations help, respectively, to reduce noise and localise more accurately the areas where brain activity takes place. Furthermore, Table \ref{tab:tv} gathers the accuracy metrics for the reconstructions where also total variation and sparsity priors have been taken into account. This confirms an improvement in the reconstruction quality with respect to the baseline case, where only Gaussian priors are assumed.

\begin{table}
    \vspace{3mm}
    \caption{Accuracy scores and total computation time of a tensor-free FISTA which incorporates TV and $\ell_1$ priors by updating the weight matrix $H_1$ as in \eqref{eq:H_update_tv}.}
    \vspace{2mm}
    \label{tab:tv}
    \centering
    \begin{tabular}{ccccccc}
    \cmidrule{2-7}
    & $\gamma$ & $\delta$ & $\eta$ & RMSE & CNR & Time (min) \\
    \midrule
    Baseline case & $1$ & $0$ & $0$ & $6.99\times10^{-4}$ & $20.86$ & $4.11$ \\
    Case $1$ & $1$ & $50$ & $0$ & $6.95\times10^{-4}$ & $24.44$ & $4.52$ \\
    Case $2$ & $0$ & $50$ & $0$ & $6.92\times10^{-4}$ & $24.90$ & $6.04$ \\
    Case $3$ & $1$ & $25$ & $5$ & $6.96\times10^{-4}$ & $24.20$ & $3.24$ \\
    Case $4$ & $0$ & $25$ & $5$ & $6.91\times10^{-4}$ & $24.99$ & $4.99$ \\
    Case $5$ & $1$ & $0$ & $10$ & $7.05\times10^{-4}$ & $22.60$ & $5.67$ \\
    Case $6$ & $0$ & $0$ & $10$ & $7.02\times10^{-4}$ & $23.53$ & $5.32$ \\
    \bottomrule
\end{tabular}    
\end{table}

\begin{remark}
    In the latter experiments, we use a truncated eigendecomposition of the covariance matrix $\Gamma_x$ instead of the full matrix. Since the unknown encoding the change in absorption coefficients is assumed to be piecewise constant when total variation regularisation is applied, high-frequency modes may be disregarded when truncating the covariance matrix, which could in theory affect the reconstruction. Nevertheless, this phenomenon does not seem to occur in practice, where the reconstruction seems to have improved with respect to the baseline case and noise has been reduced. In any case, recall that the eigenvectors corresponding to the smallest eigenvalues of the finite difference matrix of the negative Laplacian correspond to high-frequency modes. A potential strategy to circumvent the aforementioned issue, whose advantage becomes more evident when the covariance matrix $\Gamma_x$ is unknown, is to substitute the truncated spectral decomposition of the covariance matrix $\Gamma_x$ by the truncated spectral decomposition of the inverse of the negative Laplacian. In this way, the reconstructed variable is a linear combination of high-frequency modes and its piecewise-constant nature is maintained. By fine-tuning certain parameters, this strategy yields similar results to the ones presented above, so they will be omitted here.
\end{remark}

Finally, we would like to understand the effect of the parameters involved in the reconstruction algorithm. In particular, we study how the reconstruction quality is affected by the maximum number of iterations of the inner loops, that is, the number of iterations after which the prior knowledge is employed to dynamically update the weight matrix $H_1$. In order to do so systematically, we employ a tensor-free FISTA where $H_1$ is updated as in \eqref{eq:H_update_tv} with $\gamma = 0$, $\delta = 50$ and $\eta = 2$, which yielded the best reconstruction accuracy metrics in the previous experiment. The results are summarised in Table \ref{tab:nrew}.

\begin{table}
    \vspace{3mm}
    \caption{Performance of a tensor-free FISTA when varying the number of iterations after which the matrix $H_1$ is updated as in \eqref{eq:H_update_tv}, where $\gamma = 0$, $\delta = 50$ and $\eta = 2$.}
    \label{tab:nrew}
    \vspace{2mm}
    \centering
    \begin{tabular}{cccccc}
        \midrule
        $n_\text{rew}$ & Outer loops & Iterations & Time (min) & RMSE & CNR \\ \midrule
        $5$ & $213$ & $1065$ & $103.50$ & $6.90\times10^{-4}$ & $25.24$ \\
        $10$ & $98$ & $980$ & $50.24$ & $6.90\times10^{-4}$ & $25.16$ \\
        $25$ & $33$ & $825$ & $10.45$ & $6.91\times10^{-4}$ & $24.99$ \\
        $50$ & $12$ & $600$ & $4.99$ & $6.91\times10^{-4}$ & $24.99$ \\
        $75$ & $6$ & $450$ & $3.14$ & $6.92\times10^{-4}$ & $24.85$ \\
        $100$ & $4$ & $400$ & $3.78$ & $6.93\times10^{-4}$ & $24.66$ \\
        $250$ & $3$ & $750$ & $2.00$ & $6.92\times10^{-4}$ & $24.49$ \\
        $500$ & $2$ & $1000$ & $2.08$ & $6.93\times10^{-4}$ & $23.62$ \\
        \bottomrule
    \end{tabular}   
\end{table}

Observe that, independently of the value of $n_\text{nrew}$, the reconstruction quality of the change in absorption distribution seems to be approximately similar. However, varying such a parameter does show significant differences in the execution. In general aspects, when updating the weight matrix $H_1$ every few iterations, the tensor-free FISTA requires many iterations and a long execution time to converge towards a solution, since the subprocesses in the inner loops never manage to converge and the path towards a solution is rather slow. On the other hand, increasing the value of~$n_\text{rew}$ leads to faster algorithms requiring less iterations. This trend breaks, however, for very high values of~$n_\text{rew}$, due to the fact that the stopping criterion is satisfied in the early outer loops of the algorithm, and starts yielding worse reconstructions, since the effect of the prior information has not yet been taken into account. For computational purposes, it is thus relevant to find a balance between low execution time and reconstruction quality, which confirms that our initial choice $n_\text{rew} = 50$ is a reasonable choice for this problem.

\begin{figure}
    \centering
    \includegraphics[width=0.5\linewidth]{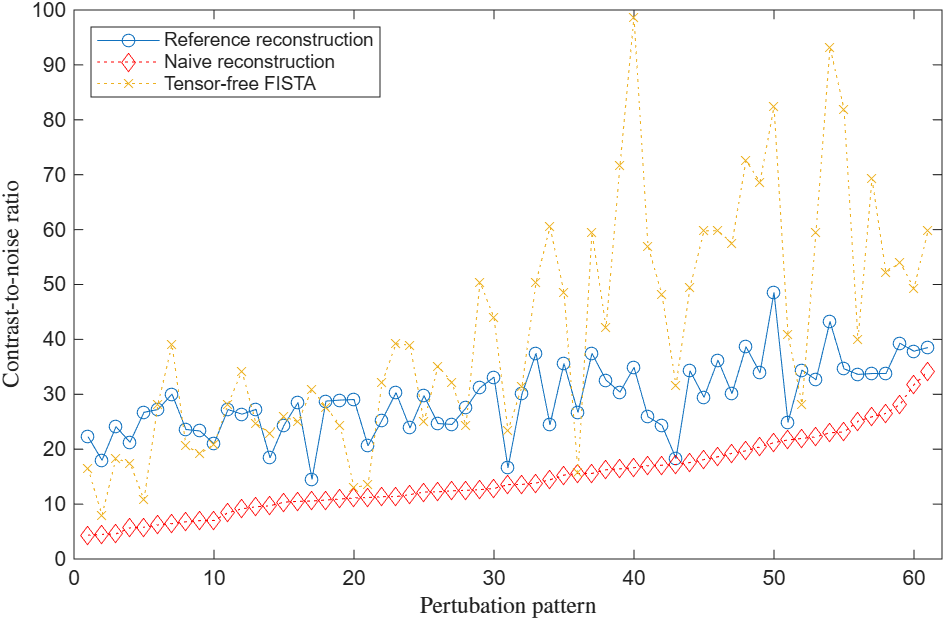}
    \caption{CNR of the reconstructions for different perturbation patterns.}
    \label{fig:pert_patterns}
\end{figure}

As a final test, let us also evaluate the performance of our prior-informed tensor-free FISTA, where the weight matrix $H_1$ is updated every $50$ iterations as in \eqref{eq:H_update_tv} with~$\gamma = 0$, $\delta = 25$ and $\eta = 5$, when different perturbation patterns are considered. We observe in Figure \ref{fig:pert_patterns} that the solution obtained via our tensor-free FISTA always shows a better contrast-to-noise ratio than the naive reconstruction, where the forward operator of the subject of study is assumed to be an average of the forward operators of the remaining subjects in the atlas. Interestingly, the tensor-free FISTA manages to achieve a better accuracy score than the reference reconstruction for many of the perturbation patterns, which is mainly because of the use of prior knowledge in the algorithm, which allows to reduce noise and localise more carefully where the inclusions are. While the reference reconstruction simply takes into account the Gaussian prior of the variables, the tensor-free algorithm also incorporates edge-promoting and sparsity priors. These results show a significant advantage of prior-informed tensor-free proximal methods to solve bilinear inverse problems in contrast to other existing algorithms, where handling prior information becomes trickier.

\section{Discussion and conclusions} \label{sec:conclusion}
The present paper studied tensor-free algorithm for bilinear inverse problems and presented a novel technique to directly incorporate prior information into the algorithm regarding edge preservation and sparsity of the original variables. A two-dimensional blind deconvolution problem is solved using this type of prior-informed tensor-free algorithms, and the reconstruction quality is shown to improve considerably when the priors are implicitly incorporated into the algorithm by playing with the Hilbert-space geometry of the space where the iterates live. As the main focus of the paper, we apply these algorithms to a large-scale problem in DOT, where the forward operator is not accurately known. A tensor-free FISTA where only Gaussian priors are assumed for the unknowns already yields a better reconstruction that a naive inversion technique, but incorporating edge-preserving and sparsity priors, motivated by the physical nature of haemodynamic flow in the brain, manage to reduce noise and improve the reconstructions even further.

The main limitation to this study lies in the choice of parameters involved in the tensor-free algorithms, namely, the regularisation parameter $\alpha$ and other parameters related to the update of the weight matrices, such as the reweighting parameter $\lambda$ and the weights $\delta$ and $\eta$. In our numerical experiments, these parameters have been fine-tuned manually, and whether there exists an optimal manner of choosing such parameters still remains unknown. Moreover, given that the application of randomised SVDs to singular value thresholding in inverse problems is novel, a more detailed study about its accuracy and potential improvements is still being developed. In spite of these limitations, the numerical experiments that have been presented here already reveal a significant contribution in regards to the theory of bilinear inverse problems and linear inverse problems with inaccurate forward models.

\section*{Acknowledgments}

This work was supported by the Research Council of Finland (Flagship of Advanced Mathematics for Sensing Imaging and Modelling grant 359181) and the Deutsche Forschungsgemeinschaft (DFG, German Research Foundation) within the Walter Benjamin Programme - project number 588640871.

\appendix
\section{Randomised SVD} \label{app:rsvd}
The probabilistic method used in the algorithms presented in this paper to compute partial SVDs is deeply based on that presented in \cite{halko_finding_2011}. In particular, the algorithm in \cite{halko_finding_2011} has been slightly modified so that the output left and right singular vectors are orthonormal with respect to general inner products induced by the symmetric positive definite matrices $H_1$ and $H_2$, instead of the Euclidean inner product. Let us then describe the details of the algorithm.

Let $A\in\mathbb{R}^{m\times n}$ be the matrix for which we want to determine a partial SVD of rank $k\ll\min(m,n)$ and let $p$ be an oversampling parameter. Start by constructing a randomly generated Gaussian matrix $B\in\mathbb{R}^{n\times(k+p)}$. Next, compute~$Y = AH_2B \in \mathbb{R}^{m\times(k+p)}$ and reorthonormalise its columns with respect to the matrix $H_1$. Denote the matrix with $H_1$-orthonormal columns as $Q\in\mathbb{R}^{m\times(k+p)}$, which approximately spans the column space of $A$, and note that $A \approx QQ^TH_1A$. Similarly, compute $X = A^TH_1Q \in\mathbb{R}^{n\times(k+p)}$ and reorthonormalise its columns with respect to the matrix $H_2$. Denote the matrix with $H_2$-orthonormal columns as $P\in\mathbb{R}^{n\times(k+p)}$, which approximately spans the row space of $A$, and note that $A \approx QQ^TH_1AH_2PP^T$. Finally, construct the small matrix $M = Q^TH_1AH_2P \in\mathbb{R}^{(k+p)\times(k+p)}$ and compute its standard SVD $M = \Tilde{U}\Sigma\Tilde{V}^T$, which leads to
\begin{equation}
    A \approx QMP^T = Q\Tilde{U}\Sigma\Tilde{V}^T\!P^T = \big(Q\Tilde{U}\big) \Sigma \big(P\Tilde{V}\big)^T \:.
\end{equation}
Take the first $k$ columns of the matrices $U = Q\Tilde{U}$ and $V = P\Tilde{V}$, and truncate $\Sigma$ so that it only contains the first $k$ singular values. An approximate $k$-rank partial SVD of $A$ with respect to the inner products induced by matrices $H_1$ and $H_2$ is then given by $A = U\Sigma V^T$.

The reorthogonalisation of the columns of the matrices $X$ and $Y$ can be done, for example, using Gram-Schmidt orthogonalisation method. In our simulations, we apply the modified Gram-Schmidt method with an additional reorthogonalisation, which promotes accuracy and faithfulness \cite{Björck_1994}. Moreover, numerical experiments in previous literature show that a small oversampling parameter $p$ is enough to obtain accurate results \cite{halko_finding_2011}, so we will use $p = 5$ in our numerical experiments.

Note that randomness is only present in this algorithm when constructing the Gaussian matrix $B$, which helps approximate the column and row space of the original matrix $A$. Hence, the error in the obtained partial SVD will be dominated by this approximation. Although the details of are out of the scope of this paper, Halko et al. proved that this error is proportional to the first singular value that is left out~\cite{halko_finding_2011}. For this reason, this probabilistic algorithm is especially accurate for low-rank matrices and matrices whose singular values decay exponentially fast.

In the original algorithm, when the singular values do not decay fast enough, applying some iterations of the power method may improve the numerical accuracy of the obtained decompositions. However, in our numerical results, we assume the space spanned by the right singular vectors of consecutive iterates in FISTA is similar. Hence, we reuse the right singular vectors of the previous iterates as the first columns of the new random matrix $B$, whose remaining columns are randomly generated. While yielding similar reconstruction errors as with the power iteration, we observed a significant reduction in the total computation time of the algorithm when introducing this heuristic warm-up.

\begin{remark}
    In our numerical experiments, if the rank of the current iterate in the optimisation algorithm is $k$, we will compute a partial SVD of rank $k+1$ for the following iterate, that is, we always allow the rank of consecutive iterates to increase by at most $1$. In this way, the rank of the iterates increase slowly at the beginning of the simulation, and start decreasing once enough singular vector directions have already been considered. Although this establishes some additional constraints in the search path towards an optimal solution, it is shown to lead to the true solution in some cases, while increasing considerably the computations. Nevertheless, the efficacy of this choice will be studied in more detail in the future.
\end{remark}

\section{Proof of Proposition \ref{prop:projnorm}} \label{app:projnorm}
Consider a rank-$R$ matrix $w$. By Definition \ref{def:projective_norm}, its projective norm with respect to $H_1$ and $H_2$ is given by
\begin{equation*}
    \lVert w \rVert_{\pi(H_1,H_2)} := \inf_{U,V} \left\{ \sum_{i=1}^R \lVert u_i \rVert_{H_1} \lVert v_i \rVert_{H_2} \::\: w = \sum_{i=1}^R u_iv_i^T \right\} \:,
\end{equation*}
The tensor product is invariant to scalar multiplication of the factors. For this reason, for any scalars $c_i\in\mathbb{R}$, it follows that
\begin{equation*}
    \lVert u_i \rVert_{H_1} \lVert v_i \rVert_{H_2} = \lVert c_iu_i \rVert_{H_1} \left\lVert \frac{v_i}{c_i} \right\rVert_{H_2} \:.
\end{equation*}
Since the projective norm is found by eventually taking the infimum over all possible factorisations, we can choose any particular value of~$c_i$. Let us then choose the scalars~$c_i$ such that the norms of the two factors are balanced, that is,
\begin{equation*}
    c_i^* \coloneqq \sqrt{\frac{\lVert v_i \rVert_{H_2}}{\lVert u_i \rVert_{H_1}}} \:.
\end{equation*}
For notation purposes, we denote $\tilde{u}_i = c_iu_i^*$ and $\tilde{v}_i = v_i/c_i^*$. In this way, note that
\begin{gather*}
    \lVert \tilde{u}_i \rVert_{H_1} = c_i^* \lVert u_i \rVert_{H_1} = \lVert u_i \rVert_{H_1} \sqrt{\frac{\lVert v_i \rVert_{H_2}}{\lVert u_i \rVert_{H_1}}} = \sqrt{\lVert u_i \rVert_{H_1} \lVert v_i \rVert_{H_2}} \:, \\
    \lVert \tilde{v}_i \rVert_{H_2} = \frac{1}{c_i^*} \lVert v_i \rVert_{H_2} = \lVert v_i \rVert_{H_2} \sqrt{\frac{\lVert u_i \rVert_{H_1}}{\lVert v_i \rVert_{H_2}}} = \sqrt{\lVert u_i \rVert_{H_1} \lVert v_i \rVert_{H_2}} \:,
\end{gather*}
which implies that
\begin{equation*}
    \lVert \tilde{u}_i \rVert_{H_1} \lVert \tilde{v}_i \rVert_{H_2} = \lVert u_i \rVert_{H_1} \lVert v_i \rVert_{H_2} = \frac{1}{2} \left( \lVert \tilde{u}_i \rVert_{H_1}^2 + \lVert \tilde{v}_i \rVert_{H_2}^2 \right) \:.
\end{equation*}
Consequently, instead of minimising the product of the norms of the matrix factors, the projective norm can be equivalently be computed as
\begin{equation*}
\begin{split}
    \lVert w \rVert_{\pi(H_1,H_2)} & \coloneqq \inf_{U,V} \left\{ \sum_{i=1}^R \lVert u_i \rVert_{H_1} \lVert v_i \rVert_{H_2} \::\: w = \sum_{i=1}^R u_iv_i^T \right\} \\[2mm]
    & = \inf_{U,V} \left\{ \sum_{i=1}^R \frac{1}{2} \Big( \lVert u_i \rVert_{H_1}^2 + \lVert v_i \rVert_{H_2}^2 \Big) \::\: w = \sum_{i=1}^R u_iv_i^T \right\} \:,
\end{split}
\end{equation*}
which completes the proof. \hfill \proofbox

\bibliographystyle{siamplain}
\bibliography{references}

\end{document}